\documentclass[12pt,a4paper]{amsart}
\usepackage[T1]{fontenc}
\usepackage[utf8]{inputenc}
\usepackage{amsmath,amssymb,amsthm}
\usepackage[sc]{mathpazo}
\usepackage[margin=30mm]{geometry}
\usepackage{microtype,enumitem,xcolor,needspace,booktabs,tabularx}
\definecolor{maroon}{RGB}{128,0,0}
\newcommand{\defn}[1]{\textcolor{maroon}{\emph{#1}}}
\newcommand{\mathdefn}[1]{\textcolor{maroon}{#1}}
\usepackage[section]{placeins}
\usepackage{etoolbox}
\usepackage{tikz}
\usepackage[colorlinks=true,linkcolor=blue!30!black,citecolor=blue!30!black,urlcolor=blue!55!black]{hyperref}
\makeatletter
\renewcommand{\l@section}{\@tocline{1}{0.5\baselineskip}{1pc}{}{}}
\makeatother
\hypersetup{
 pdftitle={Global Structure of K_{3,t}-Minor-Free Graphs},
 pdfauthor={Chun-Hung Liu and David R. Wood},
 pdfsubject={Layered treewidth, graph product structure, induced product structure, non-repetitive chromatic number},
 pdfkeywords={excluded minors, layered treewidth, graph product structure theory, induced graph products, queue-number, non-repetitive colouring, centred colourings, twin-width, boxicity}
}
\setlist[itemize]{topsep=4pt,itemsep=2pt,parsep=0pt,leftmargin=1.8em}
\setlist[enumerate]{topsep=4pt,itemsep=2pt,parsep=0pt,leftmargin=2em}
\newtheorem{theorem}{Theorem}[section]
\newtheorem{lemma}[theorem]{Lemma}
\newtheorem{corollary}[theorem]{Corollary}
\newtheorem{proposition}[theorem]{Proposition}
\theoremstyle{remark}

\DeclareMathOperator{\tw}{tw}
\DeclareMathOperator{\ltw}{ltw}
\DeclareMathOperator{\rtw}{rtw}
\DeclareMathOperator{\irtw}{irtw}
\DeclareMathOperator{\dist}{dist}

\DeclareMathOperator{\qn}{qn}
\newcommand{\doi}[1]{\href{https://doi.org/#1}{\nolinkurl{doi:#1}}}
\newcommand{\subsetsim}{\mathrel{\vcenter{\offinterlineskip\halign{\hfil$##$\hfil\cr\subset\cr\noalign{\kern1pt}\sim\cr}}}}
\newcommand{\ind}{\subsetsim_{\mathrm{ind}}}

\newcommand{\ttred}[1]{#1^{\mathrm{tt}}}
\numberwithin{equation}{section}
\AtBeginEnvironment{theorem}{\Needspace{5\baselineskip}}
\AtBeginEnvironment{lemma}{\Needspace{5\baselineskip}}
\AtBeginEnvironment{corollary}{\Needspace{5\baselineskip}}
\begin{document}

\title{Global structure of \texorpdfstring{$K_{3,\lowercase{t}}$}{K3t}-minor-free graphs}

\author{Chun-Hung Liu}
\thanks{Department of Mathematics, Texas A\&M University, College Station, TX, USA (\href{mailto:chliu@tamu.edu}{\texttt{chliu@tamu.edu}}). Supported in part by NSF CAREER award DMS-2144042}

\author{David R. Wood}
\thanks{School of Mathematics, Monash University, Melbourne, Australia (\href{mailto:david.wood@monash.edu}{\texttt{david.wood@monash.edu}}). Supported by the Australian Research Council and by the Natural Sciences and Engineering Research Council of Canada}

\begin{abstract}
This paper studies the global structure of $K_{3,t}$-minor-free graphs, which includes and generalises planar graphs and graphs embeddable on any fixed surface. We prove that for every integer $t\geqslant3$, every $K_{3,t}$-minor-free graph has layered treewidth at most $2t-2$. Our main result shows that for every integer $t\geqslant2$, every $K_{3,t}$-minor-free graph is a subgraph of $H\boxtimes P\boxtimes K_{3(t-1)}$, where $P$ is a path and $H$ is a planar graph with treewidth at most $3$. Previous proofs of analogous results relied on the graph minor structure theorem, and therefore gave a much larger dependence on $t$. Our proofs are combinatorial and do not use surface embeddings. As applications, we show that $K_{3,t}$-minor-free graphs have queue-number $O(t)$, non-repetitive chromatic number $O(t)$, $p$-centred chromatic number $O(tp^3\log(p+1))$, and twin-width $O(t^2)$, where the previous bounds were much larger. Finally, we prove that every $K_{3,t}$-minor-free graph is an induced subgraph of $H\boxtimes P$, where $P$ is a path and $H$ has treewidth $O(t^2)$. This bound improves the exponential bound that follows from a general result of Hlin\v{e}n\'y and Jedelsk\'y [MFCS 2024]. We also prove that induced row-treewidth can grow exponentially with row-treewidth, and that the base $8$ in the bound of Hlin\v{e}n\'y and Jedelsk\'y is optimal.

\bigskip\noindent\textbf{AI assistance.}
The proof was found by GPT-6, following the directions of the authors. The authors thoroughly revised the paper, and are responsible for the correctness of the results.
\end{abstract}

\maketitle

% \newpage
% {\setlength{\parskip}{0pt}
% \renewcommand{\baselinestretch}{1}
% \tableofcontents}
% \newpage

\section{Introduction}
\label{sec:introduction}

Excluding a complete bipartite graph $K_{3,t}$ as a minor\footnote{All graphs are finite and simple. For a graph $G$, let $\mathdefn{V(G)}$ and $\mathdefn{E(G)}$ denote its vertex and edge sets. A graph $H$ is a \defn{minor} of $G$ if $H$ is isomorphic to a graph obtained from a subgraph of $G$ by contracting edges. A graph $G$ is \defn{$H$-minor-free} if $H$ is not a minor of $G$. A class $\mathcal G$ of graphs is \defn{minor-closed} if $\mathcal G$ is closed under taking minors. Let $\mathdefn{K_n}$ denote the complete graph on $n$ vertices, and let $\mathdefn{K_{s,t}}$ denote the complete bipartite graph with parts of sizes $s$ and $t$. The \defn{Euler genus} of the orientable surface with $h$ handles is $2h$, and the \defn{Euler genus} of the non-orientable surface with $c$ cross-caps is $c$. The \defn{Euler genus} of a graph $G$ is the minimum Euler genus of a surface in which $G$ embeds without crossings. Thus planar graphs are exactly the graphs of Euler genus $0$.} provides a setting in which to extend structural results for planar graphs and for graphs embeddable on surfaces. In particular, every planar graph is $K_{3,3}$-minor-free, and more generally, every graph of Euler genus at most $g$ is $K_{3,2g+3}$-minor-free.\footnote{By Euler's formula, every bipartite graph with $n\geqslant3$ vertices and Euler genus $g$ has at most $2(n+g-2)$ edges. Since $K_{3,2g+3}$ has $2g+6$ vertices and $6g+9>2(3g+4)$ edges, its Euler genus is greater than $g$. Since Euler genus is minor-monotone, every graph of Euler genus at most $g$ is $K_{3,2g+3}$-minor-free.} 
On the other hand, $K_{3,t}$-minor-free graphs form a substantially more general class, since even $K_{3,3}$-minor-free graphs can have arbitrarily large Euler genus~\cite{Miller1987,SB1977}.

Many results in the literature bound graph parameters on $K_{3,t}$-minor-free graphs, including number of edges by Kostochka and Prince~\cite{KP2010}, chromatic number by Seymour (see \cite{KP2010}), 
toughness by Chen, Egawa, Kawarabayashi, Mohar, and Ota~\cite{CEKMO2011}, maximum degree of a spanning tree by 
Ota and Ozeki~\cite{OO2012}, list chromatic number of the square by Havet, van den Heuvel, McDiarmid, and Reed~\cite{HHMR}, and cop number by Kenter, Meger, and Turcotte~\cite{KMT2025}.

We consider the following natural question: What is the global\footnote{For our purposes, a `global' structure theorem describes the entire graph at once, unlike a `local' structure theorem which, for example, describes the structure in the neighbourhood or second neighbourhood of a vertex.} structure of $K_{3,t}$-minor-free graphs? This paper answers this question in three ways, namely via layered treewidth, via product structure, and via induced product structure.

\subsection{Layered treewidth}

Our first result describes the global structure of $K_{3,t}$-minor-free graphs in terms of layered treewidth, which refines the classical notion of treewidth.
A \defn{tree-decomposition} $(B_x:x\in V(T))$ of a graph $G$ consists of a tree $T$ and a collection $(B_x:x\in V(T))$ of sets of vertices in $G$, called \defn{bags}, such that (1) 
for each vertex $v$ of $G$, the nodes $x\in V(T)$ with $v\in B_x$ induce a non-empty connected subtree of $T$, and 
(2) the endpoints of every edge of $G$ occur together in some bag. 
The \defn{width} of a tree-decomposition $(B_x:x\in V(T))$ is $\max_{x\in V(T)}|B_x|-1$.
The \defn{treewidth} $\mathdefn{\tw(G)}$ of a graph $G$ is the minimum width of a
tree-decomposition of $G$. A graph has treewidth at most $1$ if and only if it is a forest. 
Graph classes of bounded treewidth are considered to be well understood; for example many NP-complete problems are solvable in linear time on graph classes of bounded treewidth~\cite{Courcelle1990}.

Planar graphs, however, can have large treewidth. For example, for $n\geqslant2$, the $n\times n$ grid is planar and has treewidth $n$. Hence no class that contains all planar graphs has bounded treewidth. Moreover, Robertson and Seymour~\cite{RS1986} showed that a minor-closed class has bounded treewidth if and only if it excludes some planar graph. On the other hand, planar graphs are locally tree-like, in the sense that planar graphs of bounded radius have bounded treewidth~\cite{Eppstein2000}. The following `layered treewidth' definition, independently introduced by Dujmovi\'c, Morin, and Wood~\cite{DMW2017} and by Shahrokhi~\cite{Shahrokhi2013}, captures this behaviour globally.  

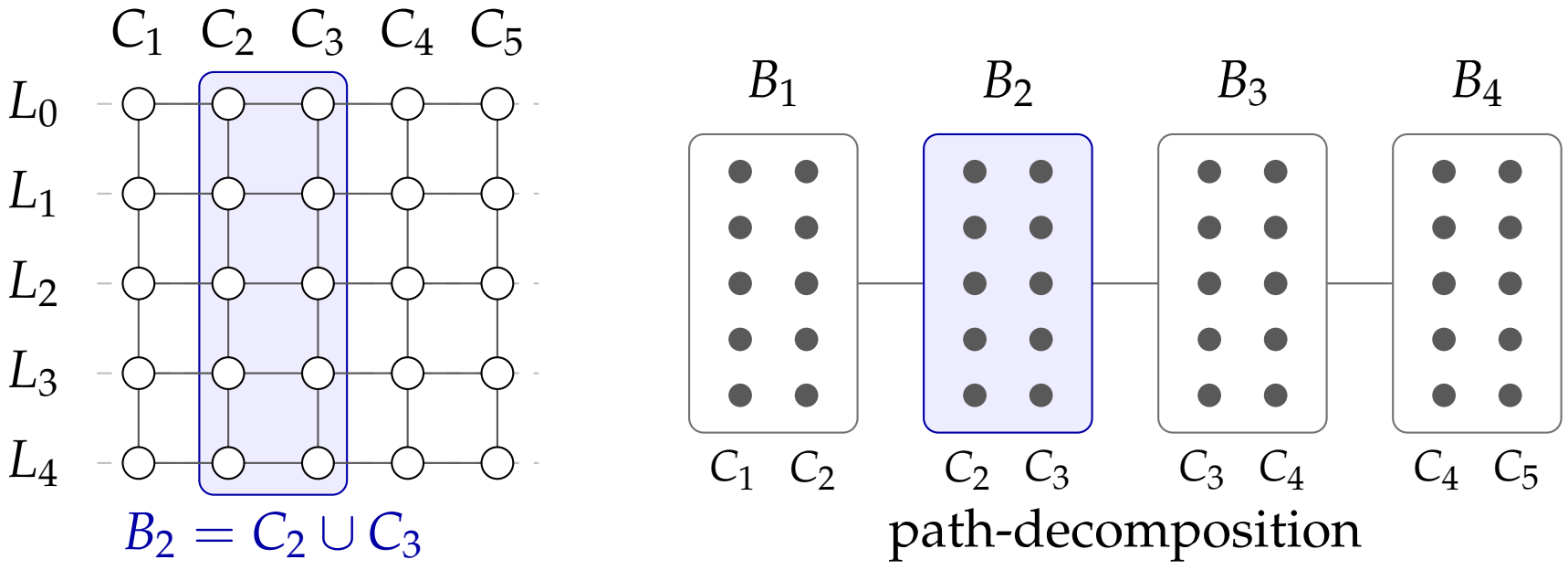
\begin{figure}[ht]
\centering
\begin{tikzpicture}[x=1cm,y=1cm,
  gridvertex/.style={circle,draw,fill=white,minimum size=2.3mm,inner sep=0pt},
  bagvertex/.style={circle,fill=black!65,minimum size=1.7mm,inner sep=0pt}]
% The grid, with rows as layers and the second bag highlighted.
\foreach \i in {0,...,4}{
  \pgfmathsetmacro{\yy}{0.65*(4-\i)}
  \draw[black!25,dashed] (-0.3,\yy)--(2.9,\yy);
  \node[anchor=east,font=\small] at (-0.42,\yy) {$L_{\i}$};
}
\filldraw[fill=blue!7,draw=blue!65!black,rounded corners=3pt]
  (0.44,-0.23) rectangle (1.51,2.83);
\foreach \i in {0,...,4}{
  \foreach \j in {0,...,3}{
    \draw[black!65] (0.65*\j,0.65*\i)--(0.65*\j+0.65,0.65*\i);
    \draw[black!65] (0.65*\i,0.65*\j)--(0.65*\i,0.65*\j+0.65);
  }
}
\foreach \i in {0,...,4}{
  \foreach \j in {0,...,4}{\node[gridvertex] at (0.65*\j,0.65*\i) {};}
}
\foreach \j in {1,...,5}{
  \node[font=\small] at (0.65*\j-0.65,3.12) {$C_{\j}$};
}
\node[font=\small,text=blue!65!black] at (0.975,-0.52) {$B_2=C_2\cup C_3$};
% A path of bags. Each miniature bag displays its two columns.
\draw[black!60] (4.6,1.3)--(9.7,1.3);
\foreach \j in {1,...,4}{
  \pgfmathsetmacro{\xx}{4.6+1.7*(\j-1)}
  \ifnum\j=2
    \filldraw[fill=blue!7,draw=blue!65!black,rounded corners=3pt]
       (\xx-0.61,0.22) rectangle (\xx+0.61,2.38);
  \else
    \filldraw[fill=white,draw=black!55,rounded corners=3pt]
       (\xx-0.61,0.22) rectangle (\xx+0.61,2.38);
  \fi
  \node[font=\small] at (\xx,2.75) {$B_{\j}$};
  \foreach \i in {0,...,4}{
    \node[bagvertex] at (\xx-0.24,0.49+0.405*\i) {};
    \node[bagvertex] at (\xx+0.24,0.49+0.405*\i) {};
  }
  \node[font=\scriptsize] at (\xx-0.29,-0.05) {$C_{\j}$};
  \pgfmathtruncatemacro{\nextcolumn}{\j+1}
  \node[font=\scriptsize] at (\xx+0.29,-0.05) {$C_{\nextcolumn}$};
}
\node[font=\small] at (7.15,-0.52) {path-decomposition};
\end{tikzpicture}
\caption{A path-decomposition of the $5\times5$ grid with layered width~$2$.}
\label{fig:layered-grid}
\end{figure}

A \defn{layering} of a graph $G$ is a sequence $(L_0,\ldots,L_\ell)$ of
pairwise disjoint, possibly empty sets of vertices of $G$, called \defn{layers},
whose union is $V(G)$, such that the endpoints of every edge of $G$ belong to the same layer or to consecutive layers. For example, for a connected graph $G$ and a vertex $r$ of $G$, the \defn{BFS layering}
rooted at $r$ is given by $L_i=\{v\in V(G):\dist_G(r,v)=i\}$ for each
integer $i\geqslant0$ up to the maximum distance from $r$ in $G$.
A \defn{BFS spanning tree} $T$ of $G$ rooted at $r$ is a spanning tree
of $G$ such that $\dist_T(r,v)=\dist_G(r,v)$ for every $v\in V(G)$. 
The \defn{layered width} of a tree-decomposition
$(B_x:x\in V(T))$ of a graph $G$ with respect to a layering
$(L_0,\ldots,L_\ell)$ of $G$ is
$\max\{|B_x\cap L_i|:x\in V(T),\ 0\leqslant i\leqslant\ell\}$, as illustrated in Figure~\ref{fig:layered-grid}. 
The \defn{layered treewidth} $\mathdefn{\ltw(G)}$ of a graph $G$ is the minimum layered width over all layerings and tree-decompositions of $G$~\cite{DMW2017}. Layered treewidth has many applications, for example to clustered colouring~\cite{DEMWW2022,LW2019,LW2024,LW2026} and asymptotic dimension~\cite{BBEGLPS2024}.

Dujmovi\'c, Morin, and Wood~\cite[Theorem~12]{DMW2017} proved that every planar graph has layered treewidth at most $3$, and more generally that every graph of Euler genus $g$ has layered treewidth at most $2g+3$. Since planar graphs have unbounded treewidth, and obviously $\ltw(G)\leqslant\tw(G)+1$, bounded layered treewidth is a substantially weaker requirement than bounded treewidth. More generally, Dujmovi\'c, Morin, and Wood showed that a minor-closed class has bounded layered treewidth if and only if it excludes some apex graph~\cite[Theorems~24 and~25]{DMW2017}, where a graph $A$ is \defn{apex} if $A-v$ is planar for some $v\in V(A)$. Deleting a vertex of $K_{3,t}$ in the part of size $3$ leaves the planar graph $K_{2,t}$, so $K_{3,t}$ is apex. Consequently, $K_{3,t}$-minor-free graphs have layered treewidth bounded by some function of $t$. However, the proof of this result relies on the graph minor structure theorem of Robertson and Seymour, and the resulting dependence on $t$ is much larger than linear. Our first main result gives a linear bound with a combinatorial proof not using the graph minor structure theorem.

\begin{theorem}\label{thm:layered}
For every integer $t\geqslant3$, every $K_{3,t}$-minor-free graph $G$ satisfies
\[
                 \ltw(G)\leqslant2t-2.
\]
Moreover, if $G$ is connected, then for every BFS layering of $G$, there is a tree-decomposition of $G$ that has layered width at most $2t-2$ with respect to this layering.
\end{theorem}

The linear dependence on $t$ in Theorem~\ref{thm:layered} is best possible, since $K_{t+2}$ is $K_{3,t}$-minor-free, and $\ltw(K_{t+2})=\left\lceil\frac{t+2}{2}\right\rceil$.

We prove Theorem~\ref{thm:layered} via a stronger rooted statement, Theorem~\ref{thm:rooted-layered}, which says that for every rooted spanning tree $T$ of a connected $K_{3,t}$-minor-free graph $G$, there is a tree-decomposition of $G$ in which every bag is covered by at most $2t-2$ root paths of $T$. Choosing $T$ to be a BFS spanning tree gives Theorem~\ref{thm:layered}, since each root path of a BFS spanning tree meets each BFS layer in at most one vertex. The proof works with a supergraph $\widehat G$ of $G$ on the same vertex set, called the \emph{extension} of $G$ with respect to $T$. We show that every minimal separator of $\widehat G$ is covered by at most $t-1$ root paths of $T$, and that every clique of $\widehat G$ is covered by at most $t+1$ root paths of $T$ (Section~\ref{sec:layered-proof}). Dallard, Milani\v{c}, and \v{S}torgel~\cite{DMS} proved that every potential maximal clique of a graph is either a clique or is contained in the union of two minimal separators. Their theorem transfers the above bounds to the bags of a tree-decomposition of $\widehat G$ (Section~\ref{sec:general-decomposition}), which gives $\max\{t+1,2(t-1)\}=2t-2$ root paths per bag for $t\geqslant3$. The proof is combinatorial, and does not use surface embeddings. 

\subsection{Product structure}\label{sec:intro-product}

A second way to describe the global structure of a graph class is to show that every graph in the class is a subgraph of a product of simple graphs. This approach, now called \defn{graph product structure theory}, was introduced by Dujmovi\'c et al.~\cite{DJMMUW2020} to resolve a long-standing open problem about the queue-number of planar graphs. Product structure has since been used to resolve several other long-standing open problems, including non-repetitive colouring~\cite{DEJWW2020}, adjacency labelling~\cite{DEGJMM2021,DGJMMW2027,DGJMMW2026}, clustered colouring, including the Clustered Hadwiger Conjecture~\cite{DEMW2023}, and twin-width~\cite{BKW2026}.

For graphs $G_1,\ldots,G_d$, the \defn{strong product}
$\mathdefn{G_1\boxtimes\cdots\boxtimes G_d}$ is the graph with vertex set
$\prod_{i=1}^dV(G_i)$ in which distinct vertices
$(v_1,\ldots,v_d),(w_1,\ldots,w_d)\in\prod_{i=1}^dV(G_i)$ are
adjacent if and only if, for every $i\in\{1,\ldots,d\}$, either
$v_i=w_i$ or $v_iw_i\in E(G_i)$.
We write $\mathdefn{G\subsetsim H}$ when $G$ is isomorphic to a subgraph of $H$.

\begin{figure}[ht]
\centering
\begin{tikzpicture}[x=1cm,y=1cm,
  graphvertex/.style={circle,draw,fill=white,minimum size=3.8mm,inner sep=0pt,font=\small},
  imageedge/.style={blue!65!black,line width=0.8pt},
  imagevertex/.style={circle,draw=blue!65!black,fill=blue!65!black,minimum size=2mm,inner sep=0pt},
  backimagevertex/.style={circle,draw=blue!65!black,fill=white,line width=0.7pt,minimum size=2mm,inner sep=0pt},
  imagelabel/.style={font=\small,text=blue!65!black,inner sep=0.4pt},
  factorvertex/.style={circle,draw,fill=white,minimum size=1.8mm,inner sep=0pt}]
\coordinate (ga) at (1.7209640,0.4427490);
\coordinate (gb) at (1.9721890,2.6510540);
\coordinate (gc) at (0.0000000,0.0000000);
\coordinate (gd) at (1.0345690,0.5828100);
\coordinate (ge) at (2.1928870,0.2494300);
\coordinate (gf) at (2.2500000,5.0000000);
\coordinate (gg) at (4.5000000,0.0000000);
\coordinate (gh) at (3.0388420,0.4409960);
\coordinate (gi) at (2.9820540,2.7580900);
\coordinate (gj) at (3.7108890,0.5366230);
\coordinate (gk) at (3.2752550,1.0555040);
\coordinate (gl) at (1.5137890,0.9718930);
\coordinate (gm) at (2.4647310,0.7410470);
\fill[blue!2] (gc)--(gg)--(gf)--cycle;
\foreach \u/\v in {a/b,a/c,a/d,a/e,a/l,b/c,b/d,b/e,b/f,b/l,c/d,c/e,c/f,c/g,d/l,e/f,e/g,e/h,e/m,f/g,f/h,f/i,f/m,g/h,g/i,g/j,h/i,h/j,h/k,h/m,i/j,i/k,j/k}{\draw[black!85,line width=0.55pt] (g\u)--(g\v);}
\foreach \u in {a,b,c,d,e,f,g,h,i,j,k,l,m}{\node[graphvertex] at (g\u) {$\u$};}
\node at (2.25,5.5) {$G$};
\draw[->,thick] (4.4,2.4)--(5.2,2.4);
\node[font=\small] at (4.8,2.7) {$\varphi$};
\begin{scope}[shift={(6.95cm,0.75cm)},x={(1.35cm,0cm)},y={(0cm,0.85cm)},z={(0.5cm,0.35cm)},
  ambientedge/.style={black!22,line width=0.25pt},
  ambientvertex/.style={circle,fill=black!30,minimum size=1.15mm,inner sep=0pt}]
\fill[blue!2] (0,0,1)--(3,0,1)--(3,4,1)--(0,4,1)--cycle;
\draw[ambientedge] (0,0,1)--(0,1,1);
\draw[ambientedge] (0,1,1)--(0,2,1);
\draw[ambientedge] (0,2,1)--(0,3,1);
\draw[ambientedge] (0,3,1)--(0,4,1);
\draw[ambientedge] (1,0,1)--(1,1,1);
\draw[ambientedge] (1,3,1)--(1,4,1);
\draw[ambientedge] (2,0,1)--(2,1,1);
\draw[ambientedge] (2,1,1)--(2,2,1);
\draw[ambientedge] (2,2,1)--(2,3,1);
\draw[ambientedge] (2,3,1)--(2,4,1);
\draw[ambientedge] (3,0,1)--(3,1,1);
\draw[ambientedge] (3,1,1)--(3,2,1);
\draw[ambientedge] (3,2,1)--(3,3,1);
\draw[ambientedge] (3,3,1)--(3,4,1);
\draw[ambientedge] (1,0,1)--(0,0,1);
\draw[ambientedge] (1,0,1)--(2,0,1);
\draw[ambientedge] (1,0,1) .. controls (1.5,0.25,1) and (2.5,0.25,1) .. (3,0,1);
\draw[ambientedge] (1,1,1)--(0,1,1);
\draw[ambientedge] (1,1,1)--(2,1,1);
\draw[ambientedge] (1,1,1) .. controls (1.5,1.25,1) and (2.5,1.25,1) .. (3,1,1);
\draw[ambientedge] (1,2,1)--(0,2,1);
\draw[ambientedge] (1,2,1)--(2,2,1);
\draw[ambientedge] (1,2,1) .. controls (1.5,2.25,1) and (2.5,2.25,1) .. (3,2,1);
\draw[ambientedge] (1,3,1)--(0,3,1);
\draw[ambientedge] (1,3,1)--(2,3,1);
\draw[ambientedge] (1,3,1) .. controls (1.5,3.25,1) and (2.5,3.25,1) .. (3,3,1);
\draw[ambientedge] (1,4,1)--(0,4,1);
\draw[ambientedge] (1,4,1)--(2,4,1);
\draw[ambientedge] (1,4,1) .. controls (1.5,4.25,1) and (2.5,4.25,1) .. (3,4,1);
\draw[ambientedge] (0,0,0)--(0,1,0);
\draw[ambientedge] (0,3,0)--(0,4,0);
\draw[ambientedge] (1,3,0)--(1,4,0);
\draw[ambientedge] (2,0,0)--(2,1,0);
\draw[ambientedge] (2,1,0)--(2,2,0);
\draw[ambientedge] (2,2,0)--(2,3,0);
\draw[ambientedge] (2,3,0)--(2,4,0);
\draw[ambientedge] (3,0,0)--(3,1,0);
\draw[ambientedge] (3,1,0)--(3,2,0);
\draw[ambientedge] (3,2,0)--(3,3,0);
\draw[ambientedge] (3,3,0)--(3,4,0);
\draw[ambientedge] (1,0,0)--(0,0,0);
\draw[ambientedge] (1,0,0) .. controls (1.5,0.25,0) and (2.5,0.25,0) .. (3,0,0);
\draw[ambientedge] (1,1,0)--(2,1,0);
\draw[ambientedge] (1,1,0) .. controls (1.5,1.25,0) and (2.5,1.25,0) .. (3,1,0);
\draw[ambientedge] (1,2,0)--(2,2,0);
\draw[ambientedge] (1,2,0) .. controls (1.5,2.25,0) and (2.5,2.25,0) .. (3,2,0);
\draw[ambientedge] (1,3,0)--(2,3,0);
\draw[ambientedge] (1,4,0)--(0,4,0);
\draw[ambientedge] (1,4,0)--(2,4,0);
\draw[ambientedge] (1,4,0) .. controls (1.5,4.25,0) and (2.5,4.25,0) .. (3,4,0);
\draw[ambientedge,densely dashed] (0,0,0)--(0,0,1);
\draw[ambientedge,densely dashed] (0,1,0)--(0,1,1);
\draw[ambientedge,densely dashed] (0,2,0)--(0,2,1);
\draw[ambientedge,densely dashed] (0,3,0)--(0,3,1);
\draw[ambientedge,densely dashed] (0,4,0)--(0,4,1);
\draw[ambientedge,densely dashed] (1,0,0)--(1,0,1);
\draw[ambientedge,densely dashed] (1,4,0)--(1,4,1);
\draw[ambientedge,densely dashed] (2,0,0)--(2,0,1);
\draw[ambientedge,densely dashed] (2,1,0)--(2,1,1);
\draw[ambientedge,densely dashed] (2,2,0)--(2,2,1);
\draw[ambientedge,densely dashed] (2,3,0)--(2,3,1);
\draw[ambientedge,densely dashed] (2,4,0)--(2,4,1);
\draw[ambientedge,densely dashed] (3,0,0)--(3,0,1);
\draw[ambientedge,densely dashed] (3,1,0)--(3,1,1);
\draw[ambientedge,densely dashed] (3,2,0)--(3,2,1);
\draw[ambientedge,densely dashed] (3,3,0)--(3,3,1);
\draw[ambientedge,densely dashed] (3,4,0)--(3,4,1);
\foreach \k in {1,0}{\foreach \t in {0,...,3}{\foreach \p in {0,...,4}{
  \node[ambientvertex] at (\t,\p,\k) {};
}}}
\node at (1.5,5.4,0) {$\varphi(G)\subseteq T\boxtimes P\boxtimes K_2$};
\coordinate (ia) at (1,1,0);
\coordinate (ib) at (1,1,1);
\coordinate (ic) at (0,1,0);
\coordinate (id) at (1,0,0);
\coordinate (ie) at (1,2,0);
\coordinate (if) at (1,2,1);
\coordinate (ig) at (0,2,0);
\coordinate (ih) at (1,3,0);
\coordinate (ii) at (1,3,1);
\coordinate (ij) at (0,3,0);
\coordinate (ik) at (0,4,1);
\coordinate (il) at (2,0,0);
\coordinate (im) at (3,3,0);
\draw[imageedge] (ia)--(ib);
\draw[imageedge] (ia) .. controls (0.6666667,0.9411765,0) and (0.3333333,0.9411765,0) .. (ic);
\draw[imageedge] (ia)--(id);
\draw[imageedge] (ia)--(ie);
\draw[imageedge] (ia) .. controls (1.3267554,0.6500739,0) and (1.6600887,0.3167405,0) .. (il);
\draw[imageedge] (ib) .. controls (0.8444036,1.4333248,0) and (0.3876135,1.2960699,0) .. (ic);
\draw[imageedge] (ib)--(id);
\draw[imageedge] (ib)--(ie);
\draw[imageedge] (ib)--(if);
\draw[imageedge] (ib)--(il);
\draw[imageedge] (ic) .. controls (0.3267554,0.6500739,0) and (0.6600887,0.3167405,0) .. (id);
\draw[imageedge] (ic) .. controls (0.4352914,1.0761449,0) and (0.7686248,1.4094783,0) .. (ie);
\draw[imageedge] (ic) .. controls (0.4579099,2.0443453,0) and (0.9147000,2.5149335,0) .. (if);
\draw[imageedge] (ic)--(ig);
\draw[imageedge] (id)--(il);
\draw[imageedge] (ie)--(if);
\draw[imageedge] (ie) .. controls (0.6666667,1.9411765,0) and (0.3333333,1.9411765,0) .. (ig);
\draw[imageedge] (ie)--(ih);
\draw[imageedge] (ie) .. controls (1.6648131,2.3426848,0) and (2.3314797,2.6760181,0) .. (im);
\draw[imageedge] (if) .. controls (0.7057225,2.3317873,0) and (0.2489324,2.1945324,0) .. (ig);
\draw[imageedge] (if)--(ih);
\draw[imageedge] (if)--(ii);
\draw[imageedge] (if) .. controls (1.9934733,2.7573287,0) and (2.5366832,2.9534072,0) .. (im);
\draw[imageedge] (ig) .. controls (0.1379298,2.5318324,0) and (0.4712631,2.8651657,0) .. (ih);
\draw[imageedge] (ig) .. controls (0.6493845,2.1431399,0) and (1.1061746,2.6137281,0) .. (ii);
\draw[imageedge] (ig)--(ij);
\draw[imageedge] (ih)--(ii);
\draw[imageedge] (ih) .. controls (0.6666667,3.0588235,0) and (0.3333333,3.0588235,0) .. (ij);
\draw[imageedge] (ih) .. controls (0.7296772,3.4025862,0) and (0.5198007,3.8731744,0) .. (ik);
\draw[imageedge] (ih) .. controls (1.6666667,3.2058824,0) and (2.3333333,3.2058824,0) .. (im);
\draw[imageedge] (ii) .. controls (0.9673479,4.0888923,0) and (0.5105577,3.9516374,0) .. (ij);
\draw[imageedge] (ii)--(ik);
\draw[imageedge] (ij)--(ik);
\node[imagevertex] at (ia) {};
\node[backimagevertex] at (ib) {};
\node[imagevertex] at (ic) {};
\node[imagevertex] at (id) {};
\node[imagevertex] at (ie) {};
\node[backimagevertex] at (if) {};
\node[imagevertex] at (ig) {};
\node[imagevertex] at (ih) {};
\node[backimagevertex] at (ii) {};
\node[imagevertex] at (ij) {};
\node[backimagevertex] at (ik) {};
\node[imagevertex] at (il) {};
\node[imagevertex] at (im) {};
\node[imagelabel,anchor=center] at (1.0000000,3.4235294,0) {$h$};
\node[imagelabel,anchor=center] at (0.7247510,1.7961488,0) {$e$};
\node[imagelabel,anchor=center] at (1.5175041,1.9106298,0) {$f$};
\node[imagelabel,anchor=center] at (0.8523969,0.7206191,0) {$a$};
\node[imagelabel,anchor=center] at (1.5851852,1.4117647,0) {$b$};
\node[imagelabel,anchor=center] at (-0.2000000,2.0000000,0) {$g$};
\node[imagelabel,anchor=center] at (0.9799865,-0.3633181,0) {$d$};
\node[imagelabel,anchor=center] at (-0.1703704,3.0000000,0) {$j$};
\node[imagelabel,anchor=center] at (0.5692355,4.5941176,0) {$k$};
\node[imagelabel,anchor=center] at (1.5381524,3.4587519,0) {$i$};
\node[imagelabel,anchor=center] at (-0.1851852,1.0000000,0) {$c$};
\node[imagelabel,anchor=center] at (2.1697221,-0.0235833,0) {$l$};
\node[imagelabel,anchor=center] at (3.0347296,3.3128213,0) {$m$};
% T itself on the horizontal coordinate direction, with no guide axis.
\draw[black!70,line width=0.55pt]
  (0,-1.2,0) .. controls (0.2,-1.0,0) and (0.8,-1.0,0) .. (1,-1.2,0);
\draw[black!70,line width=0.55pt]
  (1,-1.2,0) .. controls (1.2,-1.0,0) and (1.8,-1.0,0) .. (2,-1.2,0);
\draw[black!70,line width=0.55pt]
  (1,-1.2,0) .. controls (1.55,-0.45,0) and (2.45,-0.45,0) .. (3,-1.2,0);
\foreach \t/\lab in {0/u,1/r,2/v,3/w}{
  \node[factorvertex] at (\t,-1.2,0) {};
  \node[font=\small,anchor=north] at (\t,-1.37,0) {$\lab$};
}
\node[anchor=west] at (3.25,-1.2,0) {$T$};
% The five vertices and four edges of P, vertically.
\draw[black!70,line width=0.55pt] (-0.42,0,0)--(-0.42,4,0);
\foreach \p in {0,...,4}{
  \node[factorvertex] at (-0.42,\p,0) {};
  \node[font=\small,anchor=east] at (-0.57,\p,0) {$p_{\p}$};
}
\node[anchor=south] at (-0.42,4.35,0) {$P$};
% The K_2 edge recedes behind the page; its endpoints are unlabelled.
\draw[black!70,line width=0.55pt] (-0.42,-1.2,0)--(-0.42,-1.2,1);
\node[factorvertex] at (-0.42,-1.2,0) {};
\node[factorvertex] at (-0.42,-1.2,1) {};
\node[anchor=east] at (-0.5,-1,0) {$K_2$};

\end{scope}
\end{tikzpicture}
\caption{A planar triangulation $G$ embedded in $T\boxtimes P\boxtimes K_2$. Unused strong-product diagonals are omitted.}
\label{fig:product-example}
\end{figure}
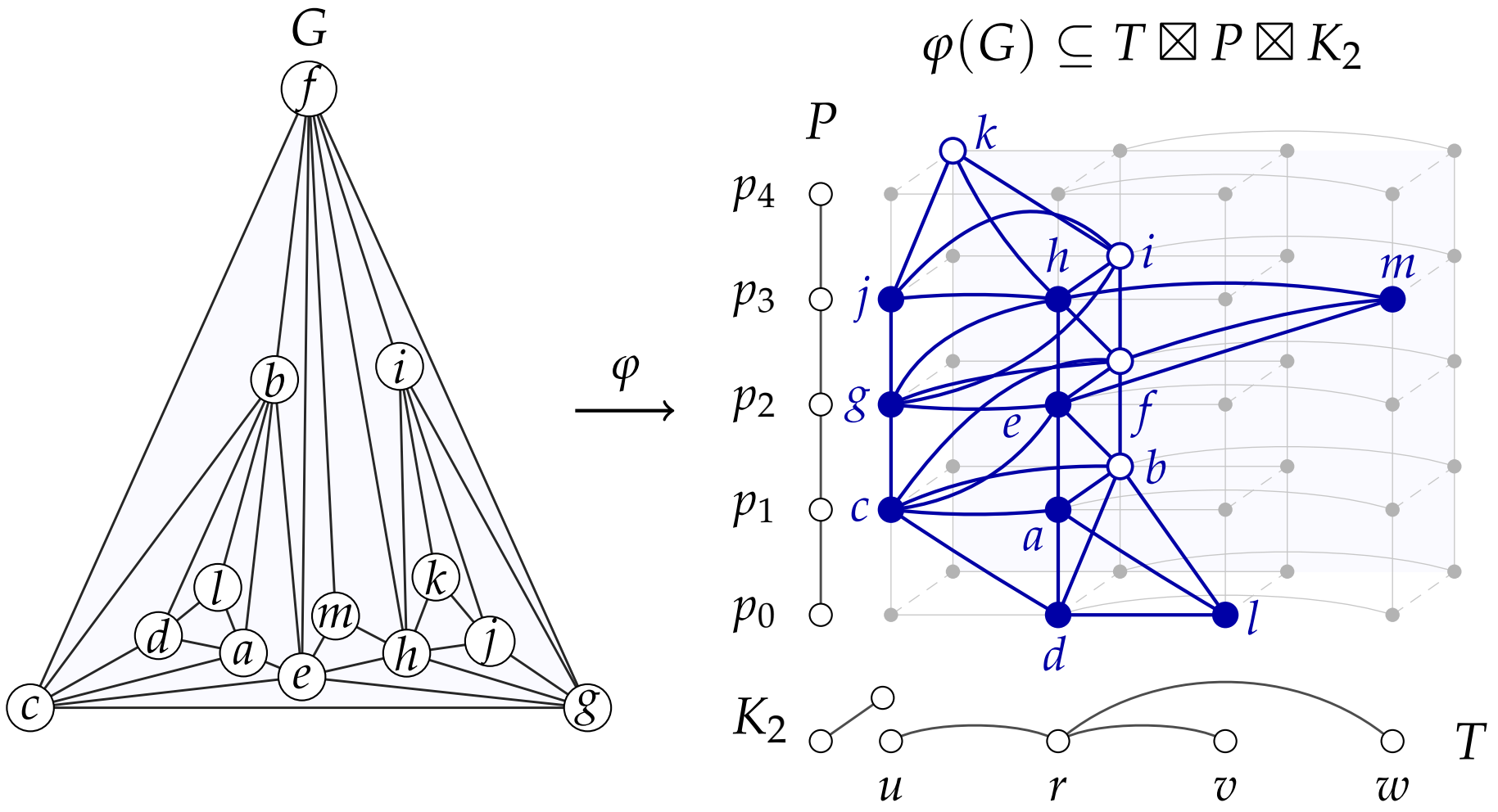

Product structure is closely related to layered treewidth. Suppose that $G\subsetsim H\boxtimes P\boxtimes K_c$, where $\tw(H)\leqslant k$ and $P$ is a path, as illustrated in Figure~\ref{fig:product-example}. Take the layers to be the preimages of the vertices of $P$, and replace each vertex of $H$ in each bag of an optimal tree-decomposition of $H$ by the corresponding vertices of $G$. This layering and tree-decomposition show that $\ltw(G)\leqslant(k+1)c$. The converse fails in general. Bose, Dujmovi\'c, Javarsineh, Morin, and Wood~\cite{BDJMW2022} constructed graphs with layered treewidth $1$ and arbitrarily large row-treewidth, where the \defn{row-treewidth} $\mathdefn{\rtw(G)}$ of $G$ is the minimum treewidth of a graph $H$ such that $G\subsetsim H\boxtimes P$ for some path $P$. Since $\tw(H\boxtimes K_c)\leqslant(k+1)c-1$ whenever $\tw(H)\leqslant k$, these graphs are not subgraphs of $H\boxtimes P\boxtimes K_c$ with $\tw(H)$ and $c$ bounded. Thus product structure is a stronger property than bounded layered treewidth. For minor-closed classes, however, the two properties are equivalent. Dujmovi\'c et al.~\cite{DJMMUW2020} showed that a minor-closed class $\mathcal G$ has bounded row-treewidth if and only if some apex graph is not in $\mathcal G$. This is the same characterisation as for bounded layered treewidth~\cite{DMW2017}.

Dujmovi\'c et al.~\cite[Theorem~36(b)]{DJMMUW2020} proved that every planar graph is a subgraph of $H\boxtimes P\boxtimes K_3$, where $H$ is planar with $\tw(H)\leqslant3$ and $P$ is a path. This result is called the \defn{planar graph product structure theorem}. The treewidth 3 bound here is best possible, even if $K_3$ is replaced by a complete graph of any fixed order~\cite{DJMMUW2020}. More generally, Distel, Hickingbotham, Huynh, and Wood~\cite[Theorem~3]{DHHW2022} showed that every graph of Euler genus $g$ is a subgraph of $H\boxtimes P\boxtimes K_{\max\{2g,3\}}$, where $H$ is planar with $\tw(H)\leqslant3$. Without a complete graph factor, Ueckerdt, Wood, and Yi~\cite[Theorem~2]{UWY2022} proved that every planar graph is a subgraph of $H\boxtimes P$, where $H$ is planar with $\tw(H)\leqslant6$. For apex-minor-free graphs, Dujmovi\'c et al.~\cite[Corollary~40]{DJMMUW2020} and Illingworth, Scott, and Wood~\cite{ISW} proved analogous results, in which the treewidth of $H$ and the size of the complete graph factor are bounded by functions of the excluded apex graph. In particular, every $K_{3,t}$-minor-free graph is a subgraph of $H\boxtimes P\boxtimes K_{c(t)}$, where $\tw(H)\leqslant3$ and $c(t)$ depends only on $t$. Again, these proofs use the graph minor structure theorem, and the function $c(t)$ is very large. Theorem~\ref{thm:layered} and the partition theorem of Illingworth, Scott, and Wood~\cite{ISW} together can be used to prove $c(t)= O(t^2)$. We prove the following linear bound.

\begin{theorem}\label{thm:product}
For every integer $t\geqslant2$, every $K_{3,t}$-minor-free graph $G$ satisfies
\[
                  G\subsetsim H\boxtimes P\boxtimes K_{3(t-1)},
\]
where $P$ is a path and $H$ is planar with $\tw(H)\leqslant3$.
\end{theorem}

The linear dependence on $t$ in Theorem~\ref{thm:product} is best possible. 
Suppose that $K_{t+2}\subsetsim H \boxtimes P\boxtimes K_b$, where $a$ and $b$ are integers and $\tw(H)\leqslant a$. 
Then the projections of $K_{t+2}$ onto $H$ and onto $P$ are complete graphs, so these projections have at most $a+1$ and at most two vertices, respectively. Hence $t+2 \leqslant 2(a+1)b$. 

\subsection{Induced product structure}\label{sec:intro-induced}

Theorem~\ref{thm:product} represents every $K_{3,t}$-minor-free graph as a subgraph of a product. A representation as an \emph{induced} subgraph is more useful for parameters such as twin-width, which are monotone under taking induced subgraphs, but not under taking subgraphs. The following definitions were introduced by Hlin\v{e}n\'y and
Jedelsk\'y~\cite[Corollary~5.7]{HlinenyJedelsky2026}. 
We write $\mathdefn{G\ind H}$ when $G$ is isomorphic to an
induced subgraph of $H$. The \defn{induced row-treewidth} $\mathdefn{\irtw(G)}$ of $G$ is the minimum treewidth of a graph $H$ such that $G\ind H\boxtimes P$ for some
path $P$. By definition, 
$\rtw(G)\leqslant\irtw(G)\leqslant\tw(G)$.

Hlin\v{e}n\'{y} and Jedelsk\'{y}
\cite[Corollary~5.7]{HlinenyJedelsky2026} proved that every graph $G$ satisfies
\begin{equation}
\label{eq:induced-HJ}
 \irtw(G)\leqslant3\bigl(\rtw(G)+1\bigr)8^{\rtw(G)+1}.
\end{equation}
(Their more general result allows a graph of bounded maximum degree in
place of the path~$P$~\cite[Theorem~5.2]{HlinenyJedelsky2026}.)
So row-treewidth and induced row-treewidth are bounded on the same
graph classes. For example, if $G$ is $K_{3,t}$-minor-free, then Theorem~\ref{thm:product} and \eqref{eq:induced-HJ} give $\irtw(G)\leqslant 36(t-1)8^{12(t-1)}$. We improve this exponential bound to quadratic.

\begin{theorem}\label{thm:induced-product-main_intro}
For every integer $t\geqslant3$, every $K_{3,t}$-minor-free graph $G$ is
isomorphic to an induced subgraph of $H\boxtimes P$, where $P$ is a path and $\tw(H)= O(t^2)$.
\end{theorem}

In Section~\ref{sec:induced-product}, we prove Theorem~\ref{thm:induced-product-main_intro} and the following theorem (Theorem~\ref{thm:induced-exponential_intro}) stating that the exponential dependence in~\eqref{eq:induced-HJ} is unavoidable, and in fact the base 8 in the exponential function in \eqref{eq:induced-HJ} is best possible. Thus a linear bound on row-treewidth alone cannot yield a polynomial bound on induced row-treewidth.

\begin{theorem}\label{thm:induced-exponential_intro}
For every integer $k\geqslant1$, there is a graph $G_k$ such that
$$ \rtw(G_k)\leqslant k
 \qquad\text{and}\qquad
 \irtw(G_k)+1\geqslant\frac{8^k}{48}.
$$
\end{theorem}

In addition, unlike the subgraph setting, we show that the exponential lower bound in Theorem~\ref{thm:induced-exponential_intro} still holds when a third complete graph factor of arbitrary order is allowed in the product. We also prove a linear lower bound on the induced row-treewidth of $K_{3,t}$-minor-free graphs even with such a factor.

\subsection{Applications}

Our structural theorems have several consequences for $K_{3,t}$-minor-free graphs, which are summarised in Table~\ref{tab:application-bounds}. 

\medskip
\paragraph{\upshape\bfseries Applications of layered treewidth.}
Every $n$-vertex graph with layered treewidth $k$ has treewidth at most $2\sqrt{kn}-1$~\cite{DMW2017}. So by Theorem~\ref{thm:layered}, every $n$-vertex $K_{3,t}$-minor-free graph has treewidth at most $2\sqrt{(2t-2)n}-1$. This bound improves the constant in the bound $8\sqrt{2(t-1)n}-1$, which follows from a theorem of Illingworth, Scott, and Wood~\cite[Theorem~3]{ISW}. Similarly, a BFS layering from a centre of a connected graph of radius $r$ has at most $r+1$ layers. Hence, by Theorem~\ref{thm:layered}, every $K_{3,t}$-minor-free graph of radius $r$ has treewidth at most $(r+1)(2t-2)-1$. For comparison, Hendrey and Wood~\cite[Corollary~6 and Theorem~7]{HendreyWood2025} obtained the bounds $t^{O(t)}r$ and $O^{\ast}(r^9t^{9/2})$ for $K_{3,t}$-minor-free graphs of radius $r$, where $O^{\ast}$ suppresses polylogarithmic factors. Our bound has linear dependence on both $r$ and $t$. In Section~\ref{sec:boxicity}, we combine Theorem~\ref{thm:layered} with a bound of Scott and Wood~\cite{SW2020} on boxicity in terms of layered treewidth to conclude that $K_{3,t}$-minor-free graphs have boxicity at most $12t-8$, which improves the bound $135(t-1)$ of Esperet and Wiechert~\cite{EW2018}.

\medskip
\paragraph{\upshape\bfseries Applications of product structure.}
Combining Theorem~\ref{thm:product} with known results for strong products, we show that every $K_{3,t}$-minor-free graph has queue-number  $O(t)$ (Section~\ref{sec:queues}), non-repetitive chromatic number  $O(t)$ (Section~\ref{sec:nonrep}), and $p$-centred chromatic number $O(tp^3\log(p+1))$ (Section~\ref{sec:p-centred}). For each of these parameters, the previous bounds for $K_{3,t}$-minor-free graphs came from general results for apex-minor-free graphs~\cite{DEJWW2020,DJMMUW2020,HLMR2026}, with an inexplicit dependence on $t$. For each fixed integer $\ell\geqslant2$, we also show that every $n$-vertex $K_{3,t}$-minor-free graph has $\ell$-ranking number $O_\ell(t\log n/\log\log\log n)$ (Section~\ref{sec:vertex-ranking}). In Section~\ref{sec:twinwidth}, we show that $K_{3,t}$-minor-free graphs have twin-width and reduced bandwidth $O(t^2)$. This proof combines Theorem~\ref{thm:product}, a contraction argument of Bonnet, Kwon, and Wood~\cite{BKW2026}, and a linear bound on the number of neighbourhood traces, whose proof uses Theorem~\ref{thm:layered}. The previous bound on twin-width was doubly exponential in $t$~\cite{BD2023,BKTW2022}.

\begin{table}[!ht]
\centering
\caption{Bounds for $K_{3,t}$-minor-free graphs with $t\geqslant3$.}
\label{tab:application-bounds}
\small
\renewcommand{\arraystretch}{1.2}
\begin{tabularx}{\textwidth}{@{}>{\raggedright\arraybackslash}Xllll@{}}
\toprule
parameter & previous bound & reference & bound here & section\\
\midrule
layered treewidth
 & $O_t(1)$ & \cite{DMW2017}
 & $2t-2$ & \ref{sec:layered-proof}\\
treewidth-$3$ product structure
 & $K_{O_t(1)}$ & \cite{DMW2017,ISWarxiv}
 & $K_{3(t-1)}$ & \ref{sec:product-proofs}\\
boxicity
 & $135(t-1)$ & \cite{EW2018}
 & $12t-8$ & \ref{sec:boxicity}\\
queue-number
 & $O_t(1)$ & \cite{DJMMUW2020}
 & $O(t)$ & \ref{sec:queues}\\
non-repetitive chromatic number
 & $O_t(1)$ & \cite{DEJWW2020}
 & $O(t)$ & \ref{sec:nonrep}\\
$p$-centred chromatic number
 & $O_t(p^3\log(p+1))$ & \cite{HLMR2026}
 & $O(tp^3\log(p+1))$ & \ref{sec:p-centred}\\
$\ell$-ranking number ($\ell\geqslant2$)
 & $O_{t,\ell}\!\left(\frac{\log n}{\log\log\log n}\right)$ & \cite{DMW2017,ISWarxiv,BDJM2022}
 & $O_\ell\!\left(\frac{t\log n}{\log\log\log n}\right)$ & \ref{sec:vertex-ranking}\\
twin-width
 & $2^{2^{O(t)}}$ & \cite{BD2023,BKTW2022}
 & $O(t^2)$ & \ref{sec:twinwidth}\\
induced row-treewidth
 & $O_t(1)$ & \cite{HlinenyJedelsky2026}
 & $O(t^2)$ & \ref{sec:induced-product}\\
\bottomrule
\end{tabularx}
\end{table} 

\subsection{Notation} \label{subsec:notation}

For a graph $G$ and a set $X\subseteq V(G)$, the \defn{neighbourhood} of $X$ is
$ \mathdefn{N_G(X)}:=\{v\in V(G)\setminus X: vx\in E(G) \text{ for some }x\in X\}$. 
For $v\in V(G)$, we write $\mathdefn{N_G(v)}$ for $N_G(\{v\})$, and $\mathdefn{N_G[v]}$ for
$N_G(v)\cup\{v\}$.
For $X\subseteq V(G)$, the graph $\mathdefn{G[X]}$ is the subgraph of $G$ induced by $X$,
and $\mathdefn{G-X}:=G[V(G)\setminus X]$.

A \defn{minor model} of a graph $F$ in a graph $G$ is a family
$(B_v:v\in V(F))$ of pairwise disjoint non-empty subsets of $V(G)$,
called \defn{branch sets}, such that $G[B_v]$ is connected for every $v\in V(F)$ and, for every edge $uv$ of $F$, at least one edge of $G$ joins $B_u$ and $B_v$.

For graphs $G$ and $H$, an \defn{$H$-partition} of $G$ is a partition
$(X_h:h\in V(H))$ of $V(G)$ into non-empty sets indexed by $V(H)$ such that the endpoints
of every edge of $G$ lie in the same part or in parts indexed by
adjacent vertices of $H$.
The graph $H$ is called the \defn{quotient} of the partition.

Let $T$ be a rooted tree with root $r$. 
For vertices $a,v\in V(T)$, the vertex $a$ is an \defn{ancestor} of $v$, and $v$ is a \defn{descendant} of $a$, if $a$ lies on the $r$--$v$ path in $T$. 
In particular, every vertex is an ancestor and a descendant of itself. An ancestor or descendant $a$ of $v$ is \defn{strict} if $a\neq v$.
Two vertices $u,v\in V(T)$ are \defn{comparable} if $u$ is an ancestor of $v$ or $v$ is an ancestor of $u$. 

In a rooted tree or forest $F$, a path $P$ is a \defn{root path} if
one endpoint of $P$ is the root of the component of $F$ containing $P$.
A path $P$ in a rooted tree or forest $F$ is a \defn{vertical path}
if $P$ is a subpath of a root path of $F$.
Let $T$ be a BFS spanning tree of a connected graph $G$, and consider the BFS layering of $G$ with the same root. Along a vertical path of $T$, directed away from the root, the distance from the root increases by exactly $1$ at each step. So consecutive vertices of the path are in consecutive layers, and
\begin{equation}\label{eq:bfs-paths}
\text{every vertical path of $T$ meets each layer in at most one vertex.}
\end{equation}

A set $X\subseteq V(F)$ in a rooted tree or forest $F$ is
\defn{ancestor-closed} if $X$ contains every ancestor in $F$ of each
vertex in $X$.
For an ancestor-closed set $X\subseteq V(F)$ in a rooted forest $F$,
a vertex $v\in X$ is a \defn{leaf} of $X$ if no child of $v$ in $F$
belongs to $X$.
A \defn{rooted spanning forest} $F$ of a graph $G$ is a spanning subgraph
of $G$ that is a forest, together with a choice of root for each component of $F$.
For a rooted forest $F$ and a set $S$ of vertices of $F$, the restriction $F[S]$ is rooted by choosing as the root of each component $C$ of $F[S]$  the unique vertex of $C$ closest to the root of the component of $F$ containing $C$.

\section{General decomposition tools}\label{sec:general-decomposition}

This section gives a generic method for constructing a tree-decomposition of a graph without an 
excluded-minor assumption. Section~\ref{sec:layered-proof} applies this method to prove Theorem~\ref{thm:layered}. 

Let $G$ be a graph. For distinct non-adjacent vertices $x,y$ of $G$, an
\defn{$x$--$y$ separator} is a set $S\subseteq V(G)\setminus\{x,y\}$ such
that $x$ and $y$ lie in different components of $G-S$. A
\defn{minimal separator} $S$ of $G$ is a set of vertices of $G$ such that
$S$ is an inclusion-minimal $x$--$y$ separator for some pair $x,y$ of
distinct non-adjacent vertices of $G$.
For a set $S\subseteq V(G)$, a component $C$ of $G-S$ is \defn{full}
with respect to $S$ if $N_G(C)=S$. Every minimal separator $S$ has at
least two full components. To see this, fix a pair $x,y$ for which $S$
is an inclusion-minimal $x$--$y$ separator, and let $C_x$ and $C_y$ be
the components of $G-S$ that contain $x$ and $y$, respectively. If a
vertex $v\in S$ had no neighbour in $C_x$, then $C_x$ would still be a
component of $G-(S\setminus\{v\})$, so $S\setminus\{v\}$ would also be an
$x$--$y$ separator, contrary to minimality. Hence every vertex of $S$ has
a neighbour in $C_x$, and by symmetry also in $C_y$. Since
$N_G(C_x)\subseteq S$ and $N_G(C_y)\subseteq S$, both components are full.

A graph $G$ is \defn{chordal} if $G$ has no induced cycle of length
at least 4. A \defn{minimal triangulation} $G^+$ of $G$ is a chordal graph
with $V(G^+)=V(G)$ and $E(G)\subseteq E(G^+)$ such that
$E(G^+)\setminus E(G)$ is inclusion-minimal among all such chordal graphs. A
\defn{potential maximal clique} of $G$ is a maximal clique of some minimal
triangulation of $G$. Dallard, Milani\v{c}, and
\v{S}torgel~\cite[Theorem~3.8]{DMS} proved that every potential maximal
clique of $G$ is either a clique of $G$ or is contained in the union of
two minimal separators of $G$, which leads to the following result.

\begin{lemma}\label{lem:dms-decomposition}
Every graph $G$ has a tree-decomposition in which each bag is either a
clique of $G$ or is contained in the union of two minimal separators of
$G$.
\end{lemma}

\begin{proof}
Let $G^+$ be a minimal triangulation of $G$. Since $G^+$ is chordal, it
has a tree-decomposition whose bags are exactly its maximal
cliques~\cite[Section~12.3]{Diestel}, called a
\defn{clique-tree-decomposition}. If $G^+$ is disconnected, such a
decomposition is obtained by joining clique-tree-decompositions of its
components by adding edges between their decomposition trees. Every bag is a potential maximal clique of
$G$, and therefore has the claimed property by~\cite[Theorem~3.8]{DMS}. Since $G$ is a spanning subgraph of $G^+$, every
tree-decomposition of $G^+$ is also a tree-decomposition of $G$.
\end{proof}

A function $\mu:2^{V(G)}\to\mathbb{R}_{\geqslant0}$ is \defn{monotone} if
$\mu(X)\leqslant\mu(Y)$ whenever $X\subseteq Y\subseteq V(G)$. The function $\mu$ is
\defn{subadditive} if $\mu(X\cup Y)\leqslant\mu(X)+\mu(Y)$ for all
$X,Y\subseteq V(G)$.

\begin{lemma}\label{lem:bag-measure}
Let $G$ be a graph, let $\mu:2^{V(G)}\to\mathbb{R}_{\geqslant0}$ be monotone and subadditive, and let $c,s\geqslant0$. 
If $\mu(Q)\leqslant c$ for every clique $Q$ of $G$ and if $\mu(S)\leqslant s$ for every minimal separator $S$ of $G$, then $G$ has a tree-decomposition $(B_x:x\in V(T))$ such that $\mu(B_x)\leqslant\max\{c,2s\}$ for every $x\in V(T)$.
\end{lemma}

\begin{proof}
Take the tree-decomposition given by Lemma~\ref{lem:dms-decomposition}.
If a bag $B_x$ is a clique of $G$, then $\mu(B_x)\leqslant c$ by hypothesis.
Otherwise $B_x\subseteq S_1\cup S_2$ for two minimal separators $S_1,S_2$
of $G$. By monotonicity and subadditivity, $\mu(B_x)\leqslant\mu(S_1\cup S_2)\leqslant\mu(S_1)+\mu(S_2)\leqslant2s$.
\end{proof}

Lemma~\ref{lem:bag-measure} applies to many functions. Our application uses a function that counts root paths in a prescribed spanning tree, which we now introduce. Let $T$ be a rooted tree with root $r$. 
%For vertices $a,v\in V(T)$, the vertex $a$ is an \defn{ancestor} of $v$, and $v$ is a \defn{descendant} of $a$, if $a$ lies on the $r$--$v$ path in $T$. In particular, every vertex is an ancestor and a descendant of itself. An ancestor or descendant $a$ of $v$ is \defn{strict} if $a\neq v$.
%Two vertices $u,v\in V(T)$ are \defn{comparable} if $u$ is an ancestor of $v$ or $v$ is an ancestor of $u$. 
For a set $X\subseteq V(T)$, let $\mathdefn{\rho_T(X)}$ be the minimum number of root paths of $T$ whose union contains $X$, where $\rho_T(\varnothing)=0$. The function $\rho_T$ is monotone and subadditive, since a family of root paths that covers $Y$ also covers every subset of $Y$, and the union of a cover of $X$ and a cover of $Y$ covers $X\cup Y$.
Moreover, $\rho_T(X)$ equals the number of vertices of $X$ that have no strict descendant in $X$. Indeed, these vertices are pairwise incomparable, so each root path contains at most one of them; conversely, every vertex of $X$ is an ancestor of one of these vertices, so the root paths ending at these vertices cover $X$.

We now define the auxiliary graph to which Lemma~\ref{lem:bag-measure}
will be applied. Let $G$ be a connected graph, and let $T$ be a rooted
spanning tree of $G$ with root $r$. For each vertex $v\in V(G)$, let $\mathdefn{P_v}$ be the
path in $T$ from $r$ to $v$, and let $\mathdefn{D_v}$ be the set of descendants of
$v$, including $v$ itself.
The \defn{extension} of $G$ with respect to $T$ is the graph $\mathdefn{\widehat G}$ with vertex set
$V(G)$ in which distinct vertices $x,y\in V(G)$ are adjacent if $x$ and $y$ are
comparable, or if some edge of $G$ has one end in $D_x$ and the other
end in $D_y$. Every edge $xy$ of $G$ satisfies $x\in D_x$ and
$y\in D_y$, so $G\subseteq\widehat G$. Equivalently, $\widehat G$ is
obtained from $G$ by making $V(P_u)\cup V(P_v)$ a clique for each edge
$uv$ of $G$.
If every edge of $G$ joins two comparable vertices, for example if $T$
is a depth-first search tree, then two vertices are adjacent in
$\widehat G$ if and only if they are comparable.
In that case, $\widehat G$ is the closure of $T$, which is used to
define treedepth~\cite[Chapter~6]{NOdM2012}.
For a breadth-first search tree, which is the case used to prove
Theorem~\ref{thm:layered}, $\widehat G$ may also contain edges between
incomparable vertices.

\begin{lemma}\label{lem:tree-extension}
Let $G$ be a connected graph, let $T$ be a rooted spanning tree of $G$, and
let $\widehat G$ be the extension of $G$ with respect to $T$.
Then $\widehat G$ has the following properties:
    \begin{enumerate}
        \item If $a$ is an ancestor of $v$ in $T$, then
$N_{\widehat G}[v]\subseteq N_{\widehat G}[a]$.
        \item If $S\subseteq V(G)$ is ancestor-closed in $T$, then $G-S$ and
$\widehat G-S$ have the same components.
        \item Every minimal separator of $\widehat G$ is ancestor-closed.
    \end{enumerate}
\end{lemma}

\begin{proof}
For the first property, let $a$ be an ancestor of $v$, and let $w$ be a
neighbour of $v$ in $\widehat G$ with $w\neq a$. If $w$ is comparable
with $v$, then $w$ is comparable with $a$, because $w$ and $a$ are both
ancestors of $v$ or $w$ is a descendant of $v$ and hence of $a$.
Otherwise, some edge of $G$ joins $D_w$ to $D_v$, and since
$D_v\subseteq D_a$, the same edge joins $D_w$ to $D_a$. In both cases
$w$ is adjacent to $a$. Since $v$ is comparable with $a$, also
$v\in N_{\widehat G}[a]$, which proves the claim.

For the second property, suppose that $S$ is ancestor-closed. Then every
descendant of a vertex outside $S$ also lies outside $S$. Consider an
edge $xy$ of $\widehat G-S$. 
If $x$ and $y$ are comparable, then every vertex of the path in $T$ between $x$ and $y$ is a descendant of $x$ or of $y$, so this path avoids $S$; otherwise, choose an edge $uv$ of $G$ with $u\in D_x$ and $v\in D_y$. 
The path in $T$ from $x$ to $u$, followed
by $uv$ and the path in $T$ from $v$ to $y$, is an $x$--$y$ path in
$G-S$. Thus the ends of every edge of $\widehat G-S$ lie in the same
component of $G-S$. Since $G-S$ is a spanning subgraph of $\widehat G-S$,
the two graphs have the same components.

For the third property, let $S$ be a minimal separator of $\widehat G$,
and choose two full components $C,D$ of $\widehat G-S$. Let $s\in S$, and
let $a$ be an ancestor of $s$. Since $C$ and $D$ are full, $s$ has a
neighbour in $C$ and a neighbour in $D$. By the first property, $a$
belongs to or has a neighbour in each of $C$ and $D$. If $a\notin S$,
then $a$ would join $C$ and $D$ in $\widehat G-S$, which is
impossible. Therefore $a\in S$, so $S$ is ancestor-closed.
\end{proof}

Combining Lemma~\ref{lem:bag-measure} with the function $\rho_T$ gives
the following criterion, which the next section uses to prove
Theorem~\ref{thm:layered}.

\begin{corollary}\label{cor:root-path-transfer}
Let $G$ be a connected graph, let $T$ be a rooted spanning tree of $G$, and
let $\widehat G$ be the extension of $G$ with respect to $T$.
If every clique of $\widehat G$ is covered by at most $c$ root paths of $T$ and every minimal separator of $\widehat G$ is covered by at most $s$ root paths of $T$, then $G$ has a tree-decomposition whose bags are each covered by at most $\max\{c,2s\}$ root paths of $T$.
\end{corollary}

\begin{proof}
Apply Lemma~\ref{lem:bag-measure} to $\widehat G$ with $\mu=\rho_T$. Since
$G$ is a spanning subgraph of $\widehat G$, the resulting
tree-decomposition of $\widehat G$ is also a tree-decomposition of $G$.
\end{proof}

\section{Layered treewidth}\label{sec:layered-proof}

This section proves Theorem~\ref{thm:layered} for a $K_{3,t}$-minor-free graph $G$ by bounding the root-path
covering numbers of the cliques and minimal separators of the extension
$\widehat G$, and then applying Corollary~\ref{cor:root-path-transfer}.
The proof of Lemma~\ref{lem:separator-certificate}, and that of Lemma~\ref{lem:two} below, follow an idea of van den Heuvel and Wood~\cite[Lemma~21]{HW}.

\begin{lemma}\label{lem:separator-certificate}
Let $G$ be a connected graph, let $T$ be a spanning tree of $G$ rooted at a
vertex $r$, and let $\widehat G$ be the extension of $G$ with respect to
$T$.
Let $S$ be a minimal separator of $\widehat G$, and let $L$ be the set
of vertices $v\in S$ such that no child of $v$ in $T$ lies in $S$. If $|L|\geqslant2$, then
$G$ contains a $K_{3,|L|}$ minor. Consequently, if $t\geqslant2$ and $G$
is $K_{3,t}$-minor-free, then every minimal separator of $\widehat G$ is
a union of at most $t-1$ root paths of $T$.
\end{lemma}

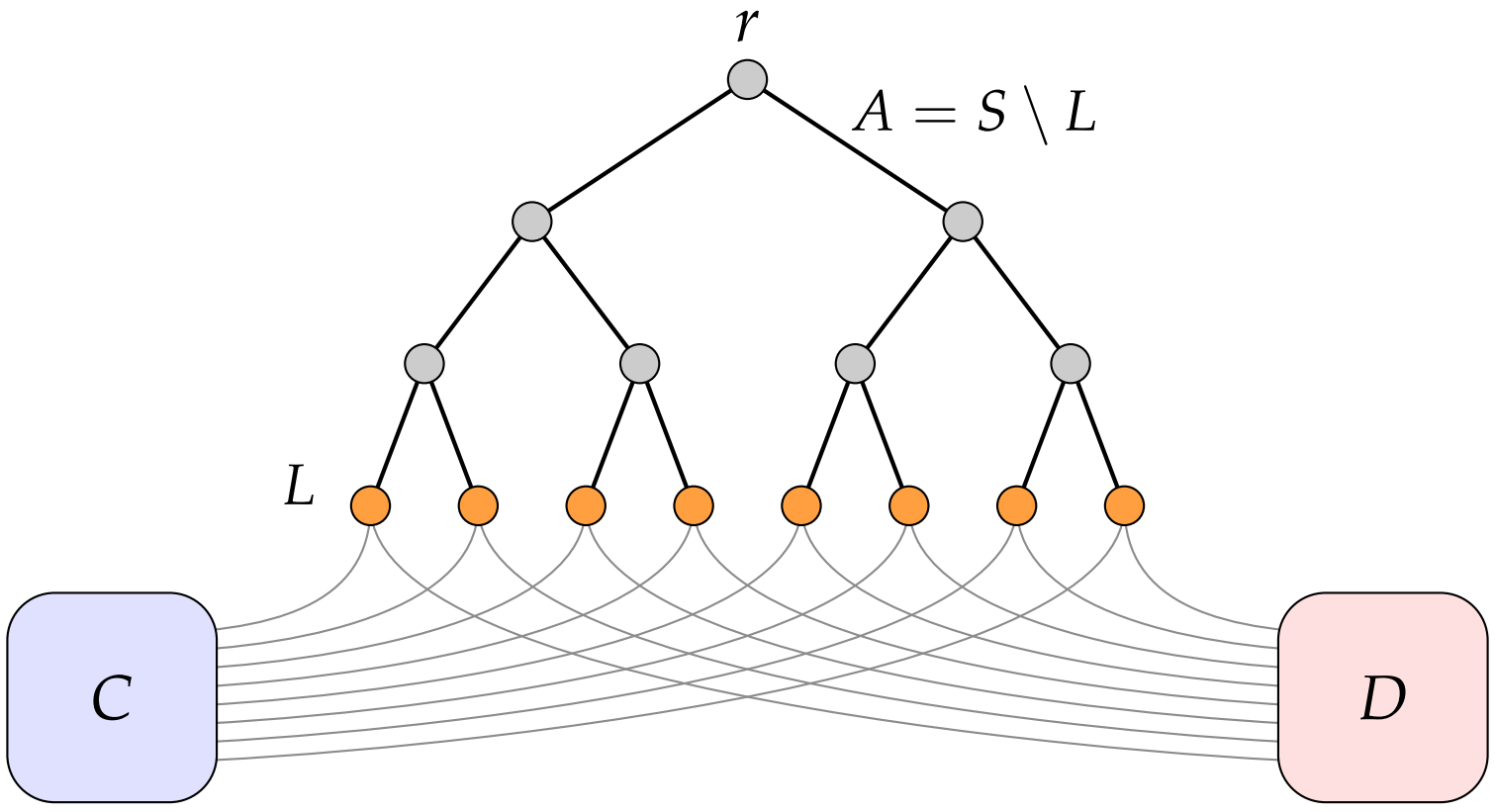
\begin{figure}[ht]
\centering
\begin{tikzpicture}[x=0.72cm,y=0.95cm,
  a/.style={circle,draw,fill=black!20,minimum size=2.6mm,inner sep=0pt},
  l/.style={circle,draw,fill=orange!75,minimum size=2.6mm,inner sep=0pt},
  blob/.style={draw,rounded corners=9pt,minimum width=1.4cm,minimum height=1.4cm}]
\foreach \i in {0,...,7}{\coordinate (l\i) at (\i,0);}
\foreach \i in {0,...,3}{\coordinate (p\i) at (2*\i+0.5,1);}
\foreach \i in {0,1}{\coordinate (q\i) at (4*\i+1.5,2);}
\coordinate (r) at (3.5,3);
\foreach \i in {0,...,7}{
  \draw[black!45] (l\i) .. controls (\i,-0.7-0.1*\i) and (-0.9,-0.9-0.13*\i) .. (-2.2,-0.9-0.13*\i);
  \draw[black!45] (l\i) .. controls (\i,-1.4+0.1*\i) and (7.9,-1.81+0.13*\i) .. (9.2,-1.81+0.13*\i);
}
\node[blob,fill=blue!12] at (-2.4,-1.35) {$C$};
\node[blob,fill=red!12] at (9.4,-1.35) {$D$};
\draw[thick] (r)--(q0) (r)--(q1);
\foreach \i in {0,1}{\draw[thick] (q\i)--(p\the\numexpr2*\i\relax) (q\i)--(p\the\numexpr2*\i+1\relax);}
\foreach \i in {0,...,3}{\draw[thick] (p\i)--(l\the\numexpr2*\i\relax) (p\i)--(l\the\numexpr2*\i+1\relax);}
\foreach \q in {r,q0,q1,p0,p1,p2,p3}{\node[a] at (\q) {};}
\foreach \i in {0,...,7}{\node[l] at (l\i) {};}
\node[anchor=south,yshift=3pt] at (r) {$r$};
\node[font=\small] at (5.6,2.75) {$A=S\setminus L$};
\node[font=\small,anchor=east] at (-0.3,0.15) {$L$};
\end{tikzpicture}
\caption{Illustration of the proof of Lemma~\ref{lem:separator-certificate}.}
\label{fig:separator-tree}
\end{figure}

\begin{proof}
By Statement 3 of Lemma~\ref{lem:tree-extension}, $S$ is ancestor-closed. 
Since $\widehat G$ is connected, $S$ is non-empty, so $r\in S$. 
Choose two full components $C,D$ of $\widehat G-S$. 
By Statement 2 of Lemma~\ref{lem:tree-extension}, $C$ and $D$ are also components of $G-S$.

We first show that every $\ell\in L$ has a neighbour in $C$ in the
graph $G$. Since $C$ is full, $\ell$ is adjacent in $\widehat G$ to some
vertex $x\in C$. Since $S$ is ancestor-closed and contains $\ell$ but
neither $x$ nor any child of $\ell$, the vertex $x$ is not an ancestor
of $\ell$, and $(D_\ell\cup D_x)\cap S=\{\ell\}$. 
By the definition of $\widehat G$, since $x\ell \in E(\widehat G)$, either $x\in D_\ell$ or some edge of $G$ joins $D_\ell$ and
$D_x$. In both cases, $G[D_\ell\cup D_x]$ is connected, so it contains a path in $G$ from $\ell$ to $x$. 
This path avoids $S$ except at $\ell$, so its second vertex is in the component $C$ of $G-S$. 

By symmetry, $\ell$ also has a neighbour in $D$ in the graph $G$.

Now assume that $|L|\geqslant2$, and let $A:=S\setminus L$. Since $S$ is
ancestor-closed and contains a vertex other than $r$, the root $r$ has a
child in $S$, so $r\in A$. Every ancestor of a vertex of $A$ has a child
in $S$, so $A$ is ancestor-closed, and hence $T[A]$ is connected. For
each $\ell\in L$, the parent of $\ell$ lies in $S$ and has the child
$\ell$ in $S$, so the parent of $\ell$ lies in $A$. The sets $A$, $C$
and $D$ induce connected subgraphs of $G$, and the sets $A$, $C$, $D$
and $\{\ell\}$ for $\ell\in L$ are pairwise disjoint. As shown above, $G$ has an edge between each of $A$, $C$, $D$ and each singleton $\{\ell\}$. Hence these sets form a $K_{3,|L|}$ minor model in
$G$, in which $A$, $C$ and $D$ are the branch sets on one side and the
singletons $\{\ell\}$ are the branch sets on the other side; see 
Figure~\ref{fig:separator-tree} for an example.

Finally, suppose that $t\geqslant2$ and $G$ is $K_{3,t}$-minor-free. If
$|L|\geqslant t$, then the model above gives a $K_{3,t}$ minor in $G$.
Thus $|L|\leqslant t-1$. 
Since $S$ is ancestor-closed and every vertex of $S$ is an ancestor of some vertex of $L$, the set $S$ is the union of the $|L|$ root paths of $T$ ending at the vertices of $L$.
\end{proof}

The next lemma bounds the root-path covering number of
cliques of $\widehat G$.

\begin{lemma}\label{lem:clique-certificate}
Let $G$ be a connected graph, let $T$ be a spanning tree of $G$ rooted at a
vertex $r$, and let $\widehat G$ be the extension of $G$ with respect to
$T$.
Let $Q$ be a clique of $\widehat G$ such that
$q:=\rho_T(Q)\geqslant2$. Then $G$ contains a $K_{q+1}$ minor. Consequently,
for every integer $t\geqslant1$, if $G$ is $K_{3,t}$-minor-free, then every
clique of $\widehat G$ is covered by at most $t+1$ root paths of $T$.
\end{lemma}

\begin{proof}
Since $\rho_T(Q)=q$, there exist vertices $u_1,\ldots,u_q$ in $Q$, each having no strict descendant in $Q$. 
These vertices are pairwise incomparable, so the sets
$D_{u_1},\ldots,D_{u_q}$ are pairwise disjoint. Each set $D_{u_i}$
induces a connected subtree of $T$, and hence a connected subgraph of
$G$. For distinct $i,j$, the incomparable vertices $u_i,u_j$ are
adjacent in $\widehat G$, because $Q$ is a clique. The definition of
$\widehat G$ therefore gives an edge of $G$ between $D_{u_i}$ and
$D_{u_j}$.

Let $A:=V(T)\setminus(D_{u_1}\cup\dots\cup D_{u_q})$. The root $r$ of $T$ is comparable with every vertex, so $r$ is not one of $u_1,\dots,u_q$, and $A$ contains $r$. If a vertex lies in $D_{u_i}$, then so do all its descendants. Hence $A$ is ancestor-closed, and so $T[A]$ is connected. The parent of each $u_i$ is a strict ancestor of $u_i$, so it lies in no set $D_{u_j}$, because the vertices $u_1,\ldots,u_q$ are pairwise incomparable. Thus the parent of each $u_i$ belongs to $A$, which gives
an edge of $G$ between $A$ and each $D_{u_i}$. It follows that $A,D_{u_1},\ldots,D_{u_q}$ form a $K_{q+1}$ minor model in $G$.

Now suppose that $G$ is $K_{3,t}$-minor-free. If $q\geqslant t+2$, then
$G$ contains a $K_{t+3}$ minor, and $K_{t+3}$ contains $K_{3,t}$ as a
subgraph, which is a contradiction. Therefore $q\leqslant t+1$, and this
bound also holds trivially when $q\leqslant1$.
\end{proof}

The two previous lemmas combine to give the following strengthening
of Theorem~\ref{thm:layered}.

\begin{theorem}\label{thm:rooted-layered}
Let $t\geqslant3$, let $G$ be a connected $K_{3,t}$-minor-free graph, and let
$T$ be any rooted spanning tree of $G$. Then $G$ has a tree-decomposition
whose bags are each covered by at most $2t-2$ root paths of $T$.
\end{theorem}

\begin{proof}
Let $\widehat G$ be the extension of $G$ with respect to $T$.
Lemma~\ref{lem:separator-certificate} bounds the root-path covering number
of every minimal separator of $\widehat G$ by $t-1$, and
Lemma~\ref{lem:clique-certificate} bounds the root-path covering number of
every clique of $\widehat G$ by $t+1$. The result follows from Corollary~\ref{cor:root-path-transfer} with $s=t-1$ and $c=t+1$ since $\max\{c,2s\}=2t-2$.
\end{proof}

\begin{proof}[Proof of Theorem~\ref{thm:layered}]
If $G$ is disconnected, then apply this result to each component, let the $i$-th layer of $G$ be the union of the $i$-th layers of the components, and join the trees of the tree-decompositions by adding edges. Now assume that $G$ is connected. Consider any BFS layering of $G$, and let $T$ be a BFS spanning tree of $G$ with the same root.
By~\eqref{eq:bfs-paths}, each bag of the tree-decomposition from
Theorem~\ref{thm:rooted-layered} meets each layer in at most $2t-2$
vertices.
\end{proof}

%The two certificates also separate the contributions of excluded complete minors and excluded complete bipartite minors. Let $a\geqslant3$ and $b\geqslant2$, and let $G$ be a connected graph that has neither a $K_a$ minor nor a $K_{3,b}$ minor. Then for every rooted spanning tree $T$ of $G$, there is a tree-decomposition of $G$ whose bags are each covered by at most $\max\{a-2,2b-2\}$ root paths of $T$. Indeed, by Lemma~\ref{lem:clique-certificate}, a clique $Q$ of $\widehat G$ with $\rho_T(Q)\geqslant2$ gives a $K_{\rho_T(Q)+1}$ minor in $G$, so $\rho_T(Q)\leqslant a-2$ for every clique $Q$ of $\widehat G$, using $a\geqslant3$ when $\rho_T(Q)\leqslant1$. Lemma~\ref{lem:separator-certificate} bounds the root-path covering number of every minimal separator of $\widehat G$ by $b-1$. Corollary~\ref{cor:root-path-transfer} then gives the displayed bound.

\subsection{Boxicity}\label{sec:boxicity}

We now use Theorem~\ref{thm:layered} to improve the best known bound
on the boxicity of $K_{3,t}$-minor-free graphs. The \defn{boxicity}
$\mathdefn{\operatorname{box}(G)}$ of a graph $G$ is the minimum integer $d$ such that $G$ is the intersection graph of a family of axis-aligned boxes in $\mathbb{R}^d$ (which equals the minimum number of interval graphs on
$V(G)$ whose edge sets have intersection $E(G)$). 

A result of Esperet and
Wiechert~\cite[Theorem~5]{EW2018} implies that $K_{3,t}$-minor-free graphs
have boxicity at most $135(t-1)$.
Linear dependence on $t$ is necessary, since Roberts~\cite{Roberts1969} proved that the complete $r$-partite graph $K_{2,\ldots,2}$ has boxicity $r$, and if $r:=\lfloor(t+2)/2\rfloor$ then 
$K_{2,\ldots,2}$ is $K_{3,t}$-minor-free since it has fewer than $t+3$ vertices. Scott and Wood~\cite[Theorem~18]{SW2020} proved that $\operatorname{box}(G)\leqslant6\ltw(G)+4$ for every graph $G$.
Thus, Theorem~\ref{thm:layered} implies the following.

\begin{corollary}\label{cor:boxicity}
For every integer $t\geqslant3$, every $K_{3,t}$-minor-free graph $G$ satisfies
\[
\operatorname{box}(G)\leqslant12t-8.
\]
\end{corollary}

Our focus for Corollary~\ref{cor:boxicity} is on $K_{3,t}$-minor-free graphs.
For special cases, such as planar graphs and graphs of bounded Euler genus, better bounds are known. 
In particular, Thomassen~\cite{Thomassen1986} proved that every planar graph has boxicity at most $3$. And for graphs of Euler genus $g$, Scott and Wood~\cite[Theorem~16]{SW2020} proved the asymptotically optimal bound $O(\sqrt{g\log g})$. 

\section{Product structure}
\label{sec:product-proofs}

This section proves our product structure result, Theorem~\ref{thm:product}, which is an immediate consequence of the following key result:

\begin{theorem}\label{thm:tree}
Let $t\geqslant2$, let $G$ be a connected $K_{3,t}$-minor-free graph, and let $T$ be any
rooted spanning tree of $G$.
Then $G$ has an $H$-partition in which $H$ is planar, $\tw(H)\leqslant3$, and each
part is the union of at most $3(t-1)$ pairwise vertex-disjoint vertical
paths of $T$.
\end{theorem}

\begin{proof}[Proof of Theorem~\ref{thm:product}, assuming Theorem~\ref{thm:tree}]
First suppose that $G$ is connected.
Choose a BFS spanning tree $T$ of $G$ rooted at a vertex $r\in V(G)$, 
let $\ell$ be the maximum distance from $r$, and let
$L_i:=\{v\in V(G):\dist_G(r,v)=i\}$ for $i\in\{0,1,\dots,\ell\}$. 
Theorem~\ref{thm:tree} gives an $H$-partition $(X_h:h\in V(H))$ with
$H$ planar and $\tw(H)\leqslant3$, in which each part is the union of at
most $b:=3(t-1)$ vertical paths of $T$.
By~\eqref{eq:bfs-paths}, $|X_h\cap L_i|\leqslant b$ for all $h,i$. 
Let $P$ be the path with vertices $0,\ldots,\ell$ in order.
Assign distinct labels from $\{1,\ldots,b\}$ to the vertices in each
$X_h\cap L_i$.
Write $\lambda(v)$ for the label of $v$, and define $\varphi(v):=(h,i,\lambda(v))$ for each $v\in X_h\cap L_i$. 
Note that $\varphi$ is an injective function from $V(G)$ to $V(H \boxtimes P \boxtimes K_b)$ preserving edges, because the part coordinates of adjacent vertices are equal or adjacent in $H$ and their layer coordinates are equal or consecutive in $P$.

If $G$ is disconnected, apply the result to each component, using the same sufficiently long path $P$ for every component, and take the disjoint union of the graphs $H$.
\end{proof}

The remainder of Section~\ref{sec:product-proofs} proves Theorem~\ref{thm:tree}.

\subsection{Separators in rooted forests}\label{sec:linear}

The next two lemmas give the separators used in the proof of Theorem~\ref{thm:tree}, which is in Section~\ref{sec:linear-proof}.

\begin{lemma}\label{lem:two}
Let $t\geqslant2$ and let $G$ be a $K_{3,t}$-minor-free graph.
Suppose that $V(G)$ is partitioned into sets $W_1,W_2,W_3$, each of which
induces a connected subgraph of $G$.
Choose $u_3\in W_3$ and put $R_3:=W_3\setminus\{u_3\}$.
Let $F_3$ be a rooted spanning forest of $G[R_3]$ such that every root of
$F_3$ is adjacent to $u_3$.
Let $A_1:=N_G(W_1)\cap R_3$ and $A_2:=N_G(W_2)\cap R_3$. 
Then there is an ancestor-closed set $Y_3\subseteq R_3$ that is a union of at most
$t-1$ root paths of $F_3$ and for which no component of
$G[R_3\setminus Y_3]$ meets both $A_1$ and $A_2$.
\end{lemma}

\begin{proof}
Choose an ancestor-closed set $Y_3\subseteq R_3$ such that no component of
$G[R_3\setminus Y_3]$ meets both $A_1$ and $A_2$, and such that $|Y_3|$ is
minimum subject to this separation property.
Such a set exists because $R_3$ itself has the separation property.
If $Y_3$ is empty, the conclusion holds with no root paths.
Suppose therefore that $Y_3$ is non-empty, and let $L$ be the set of leaves
of $Y_3$ in $F_3$.

For each $y\in L$, the set $Y_3\setminus\{y\}$ is ancestor-closed.
The minimality of $Y_3$ implies that some component of $G[(R_3\setminus Y_3)\cup\{y\}]$ 
meets both $A_1$ and $A_2$.
That component contains $y$, because no component of
$G[R_3\setminus Y_3]$ meets both sets.

For $i\in\{1,2\}$, let $D_i$ be the union of $W_i$ and all components of
$G[R_3\setminus Y_3]$ that meet $A_i$.
Every component added to $W_i$ has an edge to $W_i$, so $D_i$ is connected.
No component of $G[R_3\setminus Y_3]$ meets both $A_1$ and $A_2$, so
$D_1$ and $D_2$ are disjoint.
The preceding minimality argument implies that each $y\in L$ has a
neighbour in each $D_i$.
Indeed, if $y\in A_i$, then $y$ has a neighbour in $W_i$; otherwise, a path from $y$ to $A_i$ in
$G[(R_3\setminus Y_3)\cup\{y\}]$ starts with an edge from $y$ to a component of $G[R_3\setminus Y_3]$ that meets $A_i$.

The set $Y_3\setminus L$ is ancestor-closed, so each component of $F_3[Y_3\setminus L]$ contains a root of a component of $F_3$; note this root adjacent to $u_3$.
Thus $D_3:=\{u_3\}\cup(Y_3\setminus L)$ is connected.
Each $y\in L$ is adjacent to its parent in $Y_3\setminus L$, or,
if $y$ is a root, to $u_3$.

The pairwise disjoint connected sets $D_1, D_2, D_3, \{y\}_{y\in L}$ therefore form a $K_{3,|L|}$-model in $G$. Since $G$ is $K_{3,t}$-minor-free, $|L|\leqslant t-1$. If $P_y$ is the root path of $F_3$ ending at $y$, then ancestor-closure gives $Y_3=\bigcup_{y\in L}V(P_y)$.
\end{proof}

The next lemma is proved by applying Lemma~\ref{lem:two} three times, once for each choice of the distinguished set among $W_1,W_2,W_3$.

\begin{lemma}
\label{lem:three}
Let $t\geqslant2$, and let $G$ be a $K_{3,t}$-minor-free graph.
Let $u_1,u_2,u_3$ be distinct vertices of $G$, and let $R=V(G)\setminus\{u_1,u_2,u_3\}$. 
Let $F$ be a rooted spanning forest of $G[R]$ such that every root of $F$ has a
neighbour in $\{u_1,u_2,u_3\}$.
Then there is an ancestor-closed set $Y\subseteq R$ that is a union of at most
$3(t-1)$ root paths of $F$, such that no component of
$G[R\setminus Y]$ is adjacent to all three
vertices $u_1,u_2,u_3$.
\end{lemma}

\begin{proof}
Let $F^{(1)},\ldots,F^{(m)}$ be the components of $F$, and for each $j\in\{1,\ldots,m\}$ let $\rho_j$ be the root of $F^{(j)}$. For each $j$, choose $c(j)\in\{1,2,3\}$ such that $\rho_j$ is adjacent to $u_{c(j)}$, and for each vertex $v\in V(F^{(j)})$ put $\gamma(v):=c(j)$; we call
$\gamma(v)$ the `colour' of $v$. 
For $i\in\{1,2,3\}$, let
$$R_i:=\bigcup_{j:\,c(j)=i}V(F^{(j)})\qquad\text{and}\qquad W_i:=\{u_i\}\cup R_i.$$
The sets $W_1,W_2,W_3$ partition $V(G)$.
Each $W_i$ induces a connected subgraph of $G$, because for each $j$ with
$c(j)=i$, the component $F^{(j)}$ is connected and its root $\rho_j$ is
adjacent to $u_i$.

For each $k\in\{1,2,3\}$, apply Lemma~\ref{lem:two} by taking $(W_1,W_2,W_3,u_3,F_3)=(W_{k-1},W_{k+1},W_k,u_k,F[R_k])$, where the indices are computed modulo 3, we obtain an ancestor-closed set $Y_k\subseteq R_k$ that is a union of at most $t-1$ root paths of $F[R_k]$, such that no component of $G[R_k\setminus Y_k]$ meets both $N_G(W_{k-1})\cap R_k$ and $N_G(W_{k+1})\cap R_k$.
%\begin{equation}
%N_G(W_{k-1})\cap R_k\quad\text{and}\quad N_G(W_{k+1})\cap R_k.
%\label{eq:pair}
%\end{equation}
%
%For each $k\in\{1,2,3\}$, let $\{i,j,k\}=\{1,2,3\}$ and apply Lemma~\ref{lem:two} with $W_k$ as the distinguished third set, with $u_k$ as its chosen vertex, and with the forest $F[R_k]$.
%The lemma gives an ancestor-closed set $Y_k\subseteq R_k$ that is a union of at most $t-1$ root paths of $F[R_k]$, such that no component of $G[R_k\setminus Y_k]$ meets both
%\begin{equation}
%N_G(W_i)\cap R_k\quad\text{and}\quad N_G(W_j)\cap R_k.
%\label{eq:pair}
%\end{equation}
Let $Y:=Y_1\cup Y_2\cup Y_3$, as illustrated in Figure~\ref{fig:three-colours}.
Since each $R_k$ is the union of the vertex sets of some components of
$F$, the set $Y$ is
ancestor-closed in $F$ and is a union of at most $3(t-1)$ root paths of $F$.

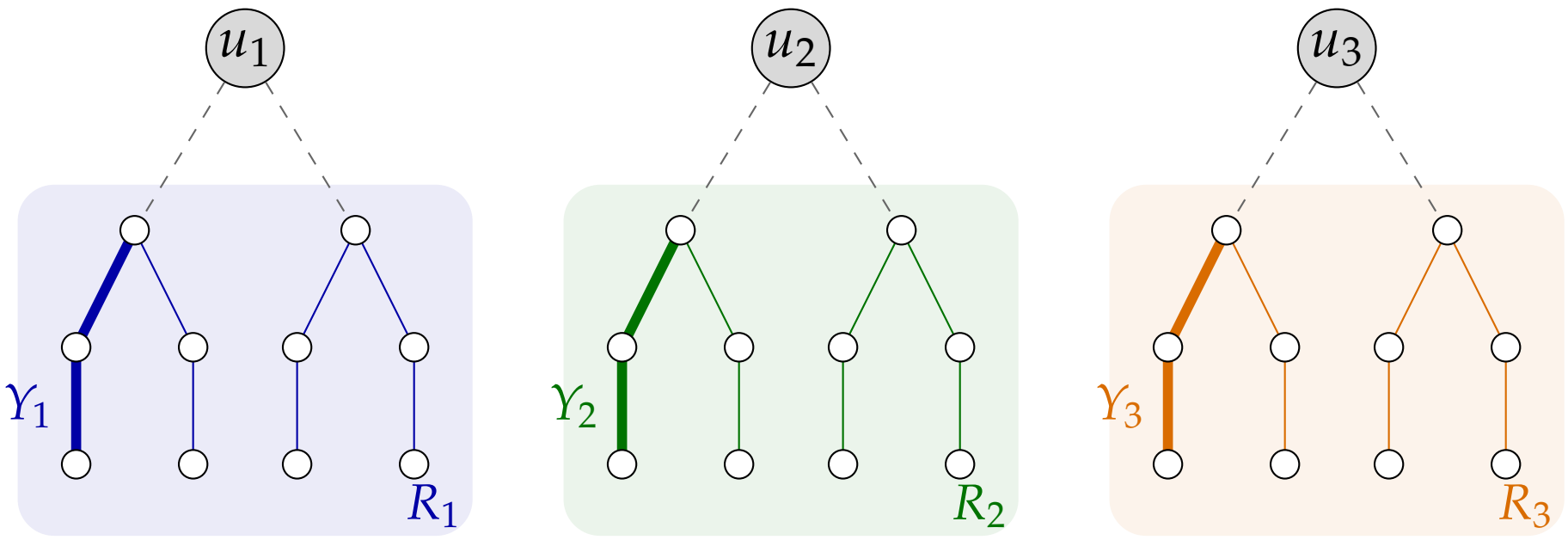
\begin{figure}[ht]
\centering
\begin{tikzpicture}[x=1cm,y=1cm,
  v/.style={circle,draw,fill=white,minimum size=2.2mm,inner sep=0pt},
  u/.style={circle,draw,fill=black!15,minimum size=6mm,inner sep=0pt}]
\foreach \i/\x/\c in {1/0/blue!65!black,2/4.2/green!45!black,3/8.4/orange!85!black}{
  \fill[\c!8,rounded corners=8pt] (\x-1.75,-0.35) rectangle (\x+1.75,2.35);
  \node[font=\small,text=\c] at (\x+1.45,-0.12) {$R_{\i}$};
  \node[u] (u\i) at (\x,3.4) {$u_{\i}$};
  \foreach \d/\s in {-0.85/a,0.85/b}{
    \coordinate (r\s) at (\x+\d,2);
    \coordinate (c\s1) at (\x+\d-0.45,1.1);
    \coordinate (c\s2) at (\x+\d+0.45,1.1);
    \coordinate (g\s1) at (\x+\d-0.45,0.2);
    \coordinate (g\s2) at (\x+\d+0.45,0.2);
    \draw[\c] (r\s)--(c\s1)--(g\s1) (r\s)--(c\s2)--(g\s2);
    \draw[dashed,black!60] (u\i)--(r\s);
  }
  \draw[\c,line width=2.2pt] (ra)--(ca1)--(ga1);
  \foreach \s in {a,b}{\foreach \q in {r\s,c\s1,c\s2,g\s1,g\s2}{\node[v] at (\q) {};}}
  \node[font=\small,text=\c,anchor=east] at (\x-1.33,0.65) {$Y_{\i}$};
}
\end{tikzpicture}
\caption{Illustration of the proof of Lemma~\ref{lem:three}.}
\label{fig:three-colours}
\end{figure}

Suppose, for a contradiction, that a component $C$ of $G[R\setminus Y]$
is adjacent to all three vertices $u_i$.
For each $i\in\{1,2,3\}$, choose an edge $u_ix_i$ with $x_i\in V(C)$.
Since $G[C]$ is connected, it has a subgraph $Q_0$ isomorphic to a tree that contains $x_1,x_2,x_3$. 
Let $Q$ be the tree obtained from $Q_0$ by adding the vertices $u_1,u_2,u_3$ and the edges $u_1x_1,u_2x_2,u_3x_3$.
Then $u_1,u_2,u_3$ are leaves of $Q$. 
Let $\gamma(u_i):=i$ for each $i\in\{1,2,3\}$.
Note that now every vertex of $Q$ has a colour.

Let $Q^*$ be the tree obtained from $Q$ by contracting each monochromatic
component of $Q$ to one vertex, coloured by the common colour of its
vertices. Then $Q^*$ is properly coloured and uses all three colours.
We claim that some vertex of $Q^*$ has neighbours of both other colours: If not, for any distinct colours $\alpha,\beta$ that have an edge between a vertex $a_\alpha$ with colour $\alpha$ and a vertex $a_\beta$ with colour $\beta$, all neighbours of $a_\alpha$ have colour $\beta$ and all neighbours of $a_\beta$ have colour $\alpha$, so connectedness of $Q^*$ then forces all vertices of $Q^*$ to use these two colours, a contradiction.
%Otherwise, fix an edge of colours $\alpha,\beta$.
%An $\alpha$-vertex with a $\beta$-neighbour can have only $\beta$-neighbours, and conversely. Connectedness then forces all vertices to use these two colours, a contradiction.

It follows that there exist $k \in \{1,2,3\}$ and a monochromatic component $Q_k$ of $Q$ with colour $k$ such that $Q_k$ has neighbours of colours $k-1$ and $k+1$, where colours are computed modulo 3.
The component $Q_k$ does not consist only of $u_k$, because $u_k$ is a leaf of $Q$.
If $u_k\in V(Q_k)$, then the unique neighbour of $u_k$ in $Q$ lies in $Q_k$, so $Q_k-u_k$ is connected and neither of the two edges from $Q_k$ to colours $k-1$ and $k+1$ is incident with $u_k$.
Let $Q'_k:=Q_k-u_k$ if $u_k\in V(Q_k)$, and $Q'_k:=Q_k$ otherwise.
For every $i \in \{k-1,k+1\}$, a neighbour of $Q'_k$ with colour $i$ is either $u_i$ or a vertex of $R_i$, so $V(Q'_k)$ intersects $N_G(W_i)\cap R_k$. %, and similarly for $j$.
Hence $Q'_k$ is a connected subgraph of $G[C\cap R_k]$ that intersects  both $N_G(W_{k-1})\cap R_k$ and $N_G(W_{k+1})\cap R_k$. 
Since $Q'_k$ avoids $Y_k$, this contradicts the choice of $Y_k$.
\end{proof}

\subsection{A rooted partition lemma}\label{sec:linear-proof}

This subsection uses the separator lemmas from Section~\ref{sec:linear} in a recursive construction to prove Theorem~\ref{thm:tree}. 
The proof deletes a set that is the union of at most $3(t-1)$ pairwise vertex-disjoint vertical paths of the prescribed forest, recurses on the remaining pieces with a contracted boundary, and glues the resulting quotients along cliques of size at most three.

\begin{lemma}\label{lem:partition}
Let $t\geqslant2$ and $b:=3(t-1)$.
Let $G$ be a $K_{3,t}$-minor-free graph, and let $U=\{u_1,\ldots,u_r\}$ be a clique of $G$ for some $r\in\{1,2,3\}$. %, called the \defn{boundary}.
Let $R:=V(G)\setminus U$.
If $F$ is a rooted spanning forest of $G[R]$ such that the root of every component of $F$ has a neighbour in $U$, then $G$ has an $H$-partition such that the following hold:
    \begin{enumerate} %[label=\textup{(\alph*)}]
        \item Each $u_i$ is a singleton part.
        \item The graph $H$ is planar and $\tw(H)\leqslant3$.
        \item Every part other than the singleton parts consisting of vertices in $U$ is a union of at most $b$ pairwise vertex-disjoint vertical paths of $F$. 
        \item If $r=3$, then the triangle $u_1u_2u_3$ of $H$ is facial in some planar embedding of $H$.
    \end{enumerate}
\end{lemma}

\begin{proof}
We induct on $(|R|,r)$ in lexicographic order to prove this lemma.
If $R=\varnothing$, take the partition into the singleton parts $\{u_1\},\ldots,\{u_r\}$ and put $H:=K_r$.

Now assume that $R\neq\varnothing$.
Let $F^{(1)},\ldots,F^{(m)}$ be the components of $F$.
Since $F$ is a spanning forest of $G[R]$, each component of $G[R]$ is
spanned by some of the trees $F^{(1)},\ldots,F^{(m)}$, and so has a
neighbour in $U$.
We identify each singleton part $\{u_i\}$ with the vertex $u_i$ of $H$.

\medskip

\noindent{\bf Claim 1:} The lemma holds if there exists $j\in\{1,\ldots,r\}$ and a component $C$ of $G[R]$ such that $C$ is not adjacent to $u_j$.

\begin{proof}
Since $C$ has a neighbour in $U$, we have $r\geqslant2$, and
$U\setminus\{u_j\}$ is a non-empty clique.
Let $G_C:=G[C\cup(U\setminus\{u_j\})]$ and $G_0:=G-C$, as in Figure~\ref{fig:partition-case1}.
The roots of $F[C]$ and of $F[R\setminus C]$ are roots of components of $F$, because $C$
is the union of the vertex sets of some of $F^{(1)},\ldots,F^{(m)}$.
A root in $C$ has a neighbour in $U$, and that neighbour is not $u_j$.
So the hypotheses of the lemma hold for $G_C$ with clique $U\setminus\{u_j\}$ and forest $F[C]$, and for $G_0$ with clique $U$ and forest $F[R\setminus C]$.
Since $|C|\leqslant|R|$ and $|U\setminus\{u_j\}|<r$, and since
$|R\setminus C|<|R|$, induction gives an $H_C$-partition of $G_C$ and an
$H_0$-partition of $G_0$ with properties (1)--(4).
Let $H$ be obtained from $H_C$ and $H_0$ by identifying their vertices
$U\setminus\{u_j\}$.
Since $C$ has no neighbour in $R\setminus C$ and no neighbour $u_j$, the
union of the two partitions is an $H$-partition of $G$.
The graphs $H_C$ and $H_0$ meet in a clique of size at most $2$, so $H$ is
planar and $\tw(H)\leqslant3$.
Every vertical path of $F[C]$ or of $F[R\setminus C]$ is a vertical path of
$F$, so every part other than the singletons consisting of vertices in $U$ satisfies~(3).
If $r=3$, then the triangle $U$ is facial in an embedding of $H_0$.
The edge $U\setminus\{u_j\}$ lies on this face and, since it lies on the cycle $U$, on one other face of $H_0$.
The edge $U\setminus\{u_j\}$ is also an edge of $H_C$, since its ends are singleton parts that form a clique of $G_C$.
Embed $H_C$ with the edge $U\setminus\{u_j\}$ on its outer face, and place
it in that other face.
The triangle $U$ remains facial, which proves~(4).
\end{proof}

By Claim~1, we may assume that every component of $G[R]$ is adjacent to every vertex of $U$.

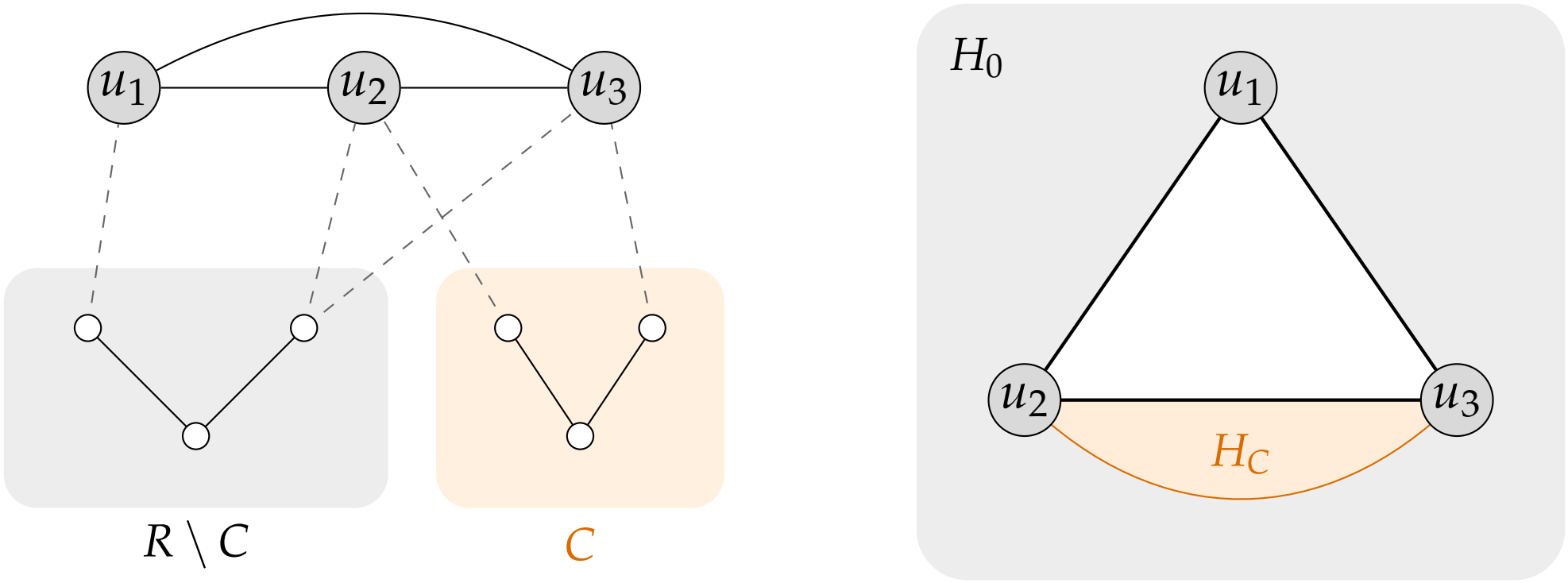
\begin{figure}[ht]
\centering
\begin{tikzpicture}[x=1cm,y=1cm,
  v/.style={circle,draw,fill=white,minimum size=2.2mm,inner sep=0pt},
  u/.style={circle,draw,fill=black!15,minimum size=6mm,inner sep=0pt}]
\fill[black!7,rounded corners=8pt] (-3,-0.3) rectangle (0.2,1.7);
\fill[orange!12,rounded corners=8pt] (0.6,-0.3) rectangle (3,1.7);
\node[font=\small] at (-1.4,-0.6) {$R\setminus C$};
\node[font=\small,text=orange!85!black] at (1.8,-0.6) {$C$};
\coordinate (a1) at (-2.3,1.2);
\coordinate (a2) at (-1.4,0.3);
\coordinate (a3) at (-0.5,1.2);
\coordinate (c1) at (1.2,1.2);
\coordinate (c2) at (1.8,0.3);
\coordinate (c3) at (2.4,1.2);
\node[u] (u1) at (-2,3.2) {$u_1$};
\node[u] (u2) at (0,3.2) {$u_2$};
\node[u] (u3) at (2,3.2) {$u_3$};
\draw (u1)--(u2)--(u3);
\draw (u1) to[bend left=28] (u3);
\draw (a1)--(a2)--(a3) (c1)--(c2)--(c3);
\draw[dashed,black!60] (a1)--(u1) (a3)--(u2) (a3)--(u3) (c1)--(u2) (c3)--(u3);
\foreach \q in {a1,a2,a3,c1,c2,c3}{\node[v] at (\q) {};}
\begin{scope}[xshift=7.3cm]
\coordinate (w1) at (0,3.2);
\coordinate (w2) at (-1.8,0.6);
\coordinate (w3) at (1.8,0.6);
\fill[black!7,rounded corners=12pt] (-2.7,-0.9) rectangle (2.7,3.9);
\fill[white] (w1)--(w2)--(w3)--cycle;
\fill[orange!15] (w2) .. controls (-0.7,-0.5) and (0.7,-0.5) .. (w3) -- cycle;
\draw[orange!85!black] (w2) .. controls (-0.7,-0.5) and (0.7,-0.5) .. (w3);
\draw[thick] (w1)--(w2)--(w3)--cycle;
\node[u] at (w1) {$u_1$};
\node[u] at (w2) {$u_2$};
\node[u] at (w3) {$u_3$};
\node[font=\small,text=orange!85!black] at (0,0.15) {$H_C$};
\node[font=\small] at (-2.2,3.45) {$H_0$};
\end{scope}
\end{tikzpicture}
\caption{Case~1 of the proof of Lemma~\ref{lem:partition}, with $r=3$ and $j=1$.}
\label{fig:partition-case1}
\end{figure}

\noindent{\bf Claim 2:} The lemma holds when $r\leqslant2$.

\begin{proof}
We first find a set $Y\subseteq R$ that is a union of at most $r$ root paths of
$F$, such that $G[Y]$ is connected and $Y$ is adjacent to every vertex of $U$.
If $r=1$, let $Y$ consist of any root of $F$.
If $r=2$, choose a component $C$ of $G[R]$, and let $J_C$ be the set of indices $j$ such that $F^{(j)}$ is contained in $C$. For each $j\in J_C$, choose a vertex $c(j)\in U$ adjacent to the root of $F^{(j)}$, and give every vertex of $F^{(j)}$ the colour $c(j)$.
If both colours occur, then the connected graph $G[C]$ has an edge $xx'$
whose ends have different colours.
In this case, let $Y$ be the union of the root paths of $F$ ending at $x$
and $x'$.
If only the colour $u_1$ occurs, choose a vertex $x\in C\cap N_G(u_2)$,
which exists since $C$ is adjacent to $u_2$, and let $Y$ be the root path
of $F$ ending at $x$.
The case in which only the colour $u_2$ occurs is symmetric.

Let $G'$ be obtained from $G$ by contracting $Y$ to a new vertex $y$, as in
Figure~\ref{fig:partition-case2}.
Then $G'$ is a minor of $G$, and $U\cup\{y\}$ is a clique of $G'$ of size
$r+1\leqslant3$.
A root $x$ of $F[R\setminus Y]$ is either a root of $F$ (and hence has a neighbour in $U$), or has its parent in $Y$ (and hence is adjacent to $y$).
Since $Y\neq\varnothing$, the inductive hypothesis applies to $G'$ with clique $U\cup\{y\}$ and forest $F[R\setminus Y]$.
Replace the singleton part $\{y\}$ of the resulting partition by $Y$.
Every edge of $G$ between distinct parts survives in $G'$, with an end in
$Y$ replaced by $y$, so the result is an $H$-partition of $G$ for the same
graph $H$.
Note that the set $Y$ is ancestor-closed and is the union of at most $2\leqslant b$ pairwise vertex-disjoint vertical paths of $F$, and every vertical path of $F[R\setminus Y]$ is a vertical path of $F$.
So the claim holds.
\end{proof}

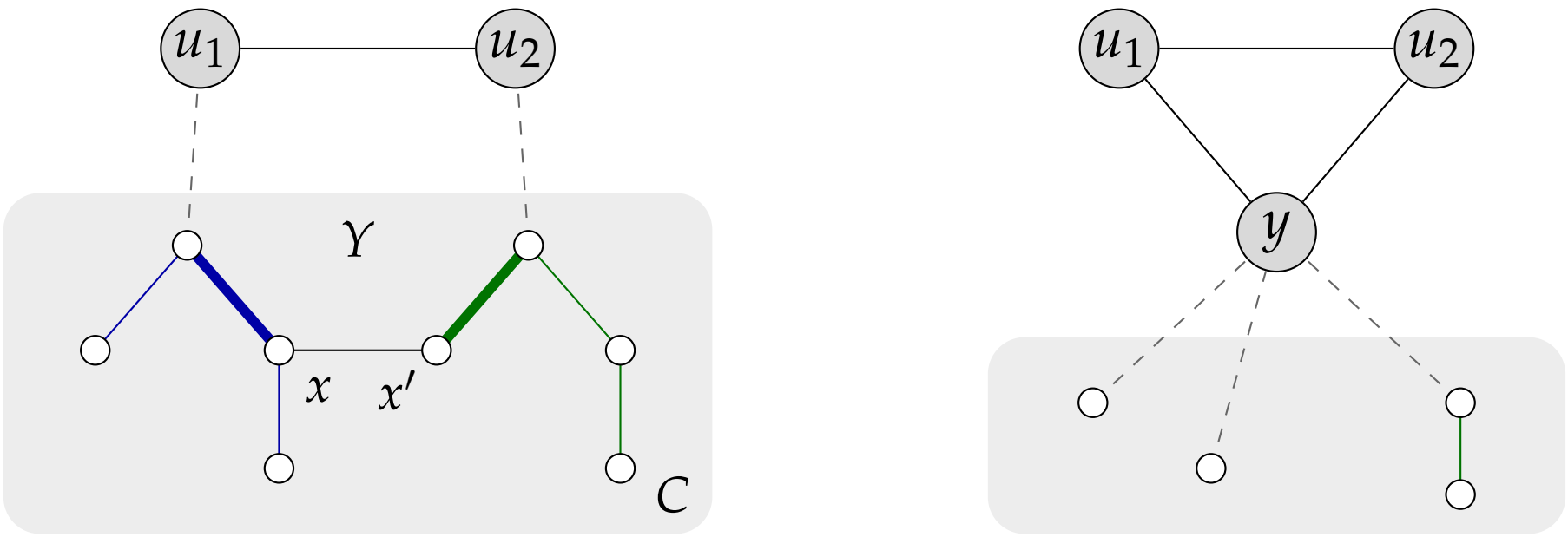
\begin{figure}[ht]
\centering
\begin{tikzpicture}[x=1cm,y=1cm,
  v/.style={circle,draw,fill=white,minimum size=2.2mm,inner sep=0pt},
  u/.style={circle,draw,fill=black!15,minimum size=6mm,inner sep=0pt}]
\fill[black!7,rounded corners=8pt] (-2.7,-0.4) rectangle (2.7,2.2);
\node[font=\small] at (2.4,-0.1) {$C$};
\coordinate (p1) at (-1.3,1.8);
\coordinate (a) at (-2.0,1.0);
\coordinate (x) at (-0.6,1.0);
\coordinate (b) at (-0.6,0.1);
\coordinate (p2) at (1.3,1.8);
\coordinate (x2) at (0.6,1.0);
\coordinate (c) at (2.0,1.0);
\coordinate (d) at (2.0,0.1);
\node[u] (u1) at (-1.2,3.3) {$u_1$};
\node[u] (u2) at (1.2,3.3) {$u_2$};
\draw (u1)--(u2);
\draw[dashed,black!60] (p1)--(u1) (p2)--(u2);
\draw[blue!65!black] (p1)--(a) (x)--(b);
\draw[green!45!black] (p2)--(c)--(d);
\draw[blue!65!black,line width=2.2pt] (p1)--(x);
\draw[green!45!black,line width=2.2pt] (p2)--(x2);
\draw (x)--(x2);
\foreach \q in {p1,a,x,b,p2,x2,c,d}{\node[v] at (\q) {};}
\node[font=\small] at (-0.3,0.7) {$x$};
\node[font=\small] at (0.3,0.7) {$x'$};
\node[font=\small] at (0,1.85) {$Y$};
\begin{scope}[xshift=7cm]
\fill[black!7,rounded corners=8pt] (-2.2,-0.4) rectangle (2.2,1.1);
\coordinate (a') at (-1.4,0.6);
\coordinate (b') at (-0.5,0.1);
\coordinate (c') at (1.4,0.6);
\coordinate (d') at (1.4,-0.1);
\node[u] (w1) at (-1.2,3.3) {$u_1$};
\node[u] (w2) at (1.2,3.3) {$u_2$};
\node[u] (y) at (0,1.9) {$y$};
\draw (w1)--(w2) (w1)--(y)--(w2);
\draw[dashed,black!60] (a')--(y) (b')--(y) (c')--(y);
\draw[green!45!black] (c')--(d');
\foreach \q in {a',b',c',d'}{\node[v] at (\q) {};}
\end{scope}
\end{tikzpicture}
\caption{Case~2 of the proof of Lemma~\ref{lem:partition}, with $r=2$, before and after contracting $Y$ (thick) to $y$.}
\label{fig:partition-case2}
\end{figure}

Therefore, we may assume $r=3$. 

Lemma~\ref{lem:three} gives an ancestor-closed set $S\subseteq R$ that is
a union of at most $b$ root paths of $F$, such that no component of
$G[R\setminus S]$ is adjacent to all three vertices of $U$.
Choose an inclusion-minimal ancestor-closed set $Y\subseteq S$ such that no component of $G[R\setminus Y]$ is adjacent to all three vertices of $U$.

Each leaf of $S$ is the end of one of the root paths that form $S$, so $S$ has at most $b$ leaves. Since $Y$ is an ancestor-closed subset of $S$, $Y$ is the union of at most $b$ pairwise vertex-disjoint vertical paths of $F$.
The set $Y$ is non-empty, because every component of $G[R]$ is adjacent to
all three vertices of $U$.

\begin{figure}[ht]
\centering
\begin{tikzpicture}[x=1cm,y=1cm,
  v/.style={circle,draw,fill=white,minimum size=2.2mm,inner sep=0pt},
  u/.style={circle,draw,fill=black!15,minimum size=6mm,inner sep=0pt},
  blob/.style={rectangle,rounded corners=3mm,draw,minimum width=11mm,minimum height=6mm,inner sep=0pt,font=\small}]
\node[u] (u1) at (0,3.7) {$u_1$};
\node[u] (u2) at (-2.9,0) {$u_2$};
\node[u] (u3) at (2.9,0) {$u_3$};
\draw (u1)--(u2)--(u3)--(u1);
\coordinate (q0) at (0,2.75);
\coordinate (q1) at (0,2.15);
\coordinate (q2) at (-0.3,1.6);
\coordinate (q3) at (0.3,1.6);
\node[blob,fill=maroon!12] (d1) at (0,0.4) {$D_1$};
\node[blob,fill=gray!20] (d2) at (1.05,1.15) {$D_2$};
\node[blob,fill=blue!10] (d3) at (-1.05,1.15) {$D_3$};
\draw[dashed,black!60] (q0)--(u1)
  (d1)--(u2) (d1)--(u3) (d1)--(q2) (d1)--(q3)
  (d2)--(u1) (d2)--(u3) (d2)--(q3)
  (d3)--(u1) (d3)--(u2) (d3)--(q2);
\draw[line width=2.2pt] (q0)--(q1)--(q2) (q1)--(q3);
\foreach \q in {q0,q1,q2,q3}{\node[v] at (\q) {};}
\node[font=\small] at (0.35,2.45) {$Y$};
\begin{scope}[xshift=7.4cm]
\node[u] (z1) at (0,3.2) {$z_1$};
\node[u] (w2) at (-2.2,0.2) {$u_2$};
\node[u] (w3) at (2.2,0.2) {$u_3$};
\draw (z1)--(w2)--(w3)--(z1);
\node[blob,fill=maroon!12] (e1) at (0,1.2) {$D_1$};
\draw[dashed,black!60] (e1)--(z1) (e1)--(w2) (e1)--(w3);
\end{scope}
\end{tikzpicture}
\caption{Case~3 of the proof of Lemma~\ref{lem:partition}. The graph $G_1$ (right) is obtained by contracting $Z_1$ to $z_1$.}
\label{fig:partition-case3}
\end{figure}
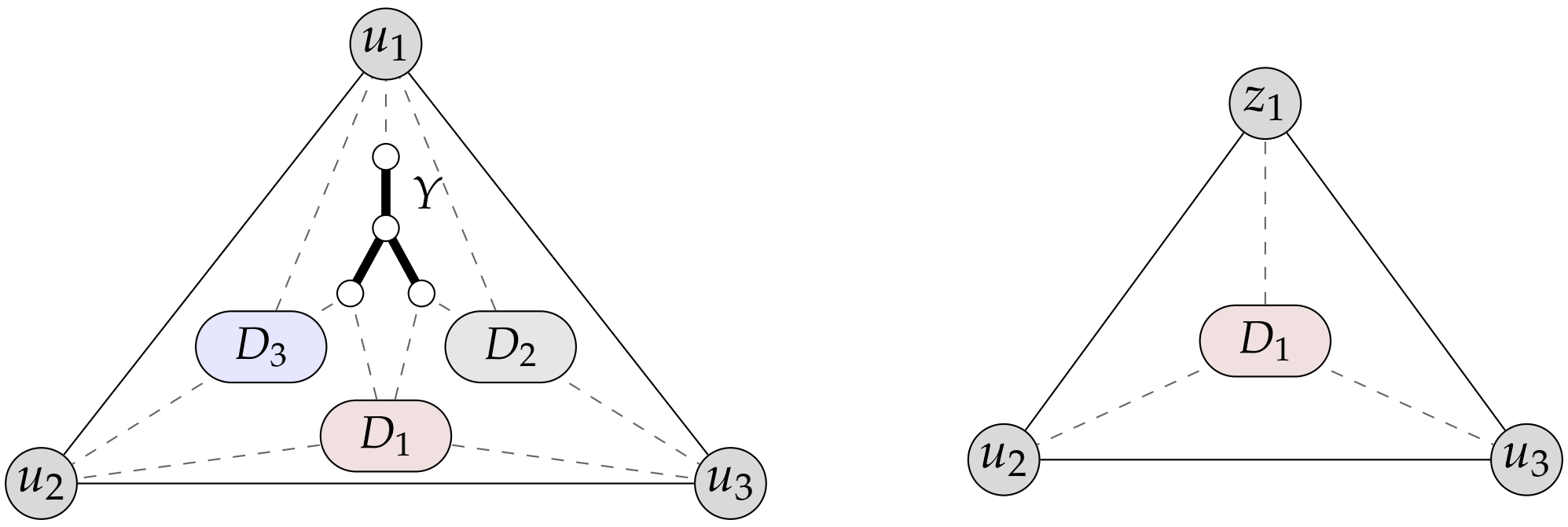

Assign each component of $G[R\setminus Y]$ the least index $j$ such that
the component has no neighbour $u_j$. For each $j\in\{1,2,3\}$, let $D_j$ be the union of the components assigned index $j$, and let $N_j$ be the union of the components of $G[R\setminus Y]$ that are adjacent to $u_j$.
Thus $D_j\cap N_j=\varnothing$.
Let $Z_j:=\{u_j\}\cup Y\cup N_j$.

We show that $G[Z_j]$ is connected for every $j \in \{1,2,3\}$.
Let $y$ be a leaf of $Y$.
The set $Y\setminus\{y\}$ is ancestor-closed.
So by the minimality of $Y$, some component $Q$ of $G[(R\setminus Y)\cup\{y\}]$ is adjacent to all three vertices of $U$, and $Q$ contains $y$.
If $y$ is adjacent to $u_j$, then the edge $yu_j$ is a path in $G[Z_j]$.
Otherwise, a shortest path from $y$ to $u_j$ in $G[Q \cup\{u_j\}]$ has its internal vertices in one component of $G[R\setminus Y]$, and that component is adjacent to $u_j$, so it lies in $N_j$.
Hence every leaf of $Y$ is joined to $u_j$ by a path in $G[Z_j]$.
Every component of $F[Y]$ contains a leaf of $Y$, and every component of
$G[N_j]$ is adjacent to $u_j$.
Thus $G[Z_j]$ is connected.

Fix $j$ with $D_j\neq\varnothing$.
Let $G_j$ be obtained from $G[D_j\cup Z_j\cup(U\setminus\{u_j\})]$ by
contracting $Z_j$ to a new vertex $z_j$, and put
$U_j:=(U\setminus\{u_j\})\cup\{z_j\}$, as in Figure~\ref{fig:partition-case3}.
Then $G_j$ is a minor of $G$, and $U_j$ is a triangle of $G_j$, because
$u_j\in Z_j$ and $U$ is a clique.
Let $x$ be a root of $F[D_j]$.
If $x$ is a root of $F$, then $x$ has a neighbour in $U$, which is not
$u_j$, so $x$ has a neighbour in $U_j$.
Otherwise, the parent $p$ of $x$ in $F$ lies outside $D_j$.
If $p\notin Y$, then $p$ and $x$ lie in the same component of
$G[R\setminus Y]$, so $p\in D_j$, which is a contradiction.
Hence $p\in Y\subseteq Z_j$, and $x$ is adjacent to $z_j$ in $G_j$.
Since $Y\neq\varnothing$, we have $|D_j|<|R|$, so the inductive hypothesis applies to $G_j$ with clique $U_j$ and forest $F[D_j]$.
This gives an $H_j$-partition of $G_j$ with properties (1)--(4).
Rename the vertex $z_j$ of $H_j$ as $Y$.

Let $H$ be obtained from a complete graph on the four vertices
$u_1,u_2,u_3,Y$ by attaching each $H_j$ with $D_j\neq\varnothing$ along the
triangle $(U\setminus\{u_j\})\cup\{Y\}$.
The parts are the singletons in $U$, the set $Y$, and the parts of the
partitions of the graphs $G_j$ that are contained in $D_j$.
These parts partition $V(G)$.

Let $vw$ be an edge of $G$ with ends in distinct parts.
If $v,w\in U\cup Y$, then the parts containing $v$ and $w$ are adjacent in
$H$, because $U\cup\{Y\}$ is a clique of $H$.
Otherwise, say $v\in D_j$.
Then $w\notin N_j\cup\{u_j\}$, and $w$ does not lie in $D_{j'}$ for
$j'\neq j$, since distinct components of $G[R\setminus Y]$ are
non-adjacent.
Hence $w\in D_j\cup Y\cup(U\setminus\{u_j\})$, and the edge $vw$, with $w$
replaced by $z_j$ if $w\in Y$, is an edge of $G_j$.
So the parts containing $v$ and $w$ are adjacent in $H_j$, and hence in $H$.
Thus the parts form an $H$-partition of $G$ satisfying~(1).

%Each $H_j$ meets the rest of $H$ in a triangle, so $\tw(H)\leqslant3$ by the first gluing fact.
Each $H_j$ meets the rest of $H$ in a triangle, so $\tw(H)\leqslant3$ since we construct $H$ by gluing graphs of treewidth at most 3 along triangles. 
For planarity, draw the central $K_4$ with $u_1u_2u_3$ as its outer face. 
Its three inner faces are bounded by the three triangles
$(U\setminus\{u_j\})\cup\{Y\}$.
%By induction, the triangle $U_j$ is facial in an embedding of $H_j$, so the second gluing fact allows $H_j$ to be placed in the corresponding inner face.
By induction, the triangle $U_j$ is facial in an embedding of $H_j$, so $H_j$ can be placed in the corresponding inner face when we glue $H_j$ on $K_4$.
The resulting drawing is planar, and the triangle $u_1u_2u_3$ remains
facial, which proves~(2) and (4).

Finally, every vertical path of $F[D_j]$ is a vertical path of $F$, so
every part satisfies~(3).
\end{proof}

\begin{proof}[Proof of Theorem~\ref{thm:tree}]
Let $r$ be the root of $T$.
Apply Lemma~\ref{lem:partition} to $G$ with clique $U=\{r\}$ and
forest $F=T-r$, in which each component is rooted at its vertex closest
to $r$.
Every root of $F$ is a child of $r$ and is therefore adjacent to $r$.
Each vertical path of $F$ and the root part $\{r\}$ is a vertical path of $T$, so the lemma gives
the required partition.
\end{proof}

\subsection{Queue layouts}\label{sec:queues}

This section uses Theorem~\ref{thm:product} to show that the queue-number of
$K_{3,t}$-minor-free graphs is $O(t)$.
Fix a graph $G$ and a linear ordering $<$ of $V(G)$.
Two edges $e,f\in E(G)$ are \defn{nested} in $<$ if $e=ab$ and
$f=cd$ with $a<c<d<b$, after exchanging $e$ and $f$ if necessary.
A set $Q\subseteq E(G)$ is a \defn{queue} with respect to $<$ if $Q$
contains no two nested edges.
A \defn{queue layout} $(<,\mathcal Q)$ of $G$ consists of a linear ordering $<$ of $V(G)$ and a partition $\mathcal Q$ of $E(G)$ into queues with respect to $<$.
The \defn{queue-number} $\mathdefn{\qn(G)}$ of a graph $G$ is the minimum number of queues in
a queue layout of $G$.
Queue layouts were introduced by Heath and Rosenberg~\cite{HR1992},
motivated by applications to fault-tolerant processor arrays, sorting with
parallel queues, and scheduling parallel processors.
Queue layouts are also closely related to three-dimensional graph drawings
of small volume~\cite{DMW2005}.
Heath, Leighton, and Rosenberg~\cite{HLR1992} conjectured that planar
graphs have bounded queue-number.

Dujmovi\'c et al.~\cite{DJMMUW2020} proved this conjecture, by showing that planar graphs have queue-number at most $49$. 
The proof was the impetus for the development of the product structure theorem for planar graphs. More generally, Dujmovi\'c, Joret, Micek, Morin, Ueckerdt, and Wood~\cite{DJMMUW2020} proved that every proper minor-closed class has bounded queue-number.
In particular, the queue-number of $K_{3,t}$-minor-free graphs is bounded by a function of $t$, but this function is not explicit.
Linear dependence on $t$ is necessary, because $K_{t+2}$ is
$K_{3,t}$-minor-free and has queue-number $\lfloor(t+2)/2\rfloor$.
We obtain a matching linear bound as follows. 

\begin{corollary}\label{cor:queues}
For every integer $t\geqslant2$, every $K_{3,t}$-minor-free graph $G$ satisfies
$$\qn(G)\leqslant\tfrac{99}{2}(t-1).$$
\end{corollary}

\begin{proof}
We require three queue-number upper bounds from the literature.
The first is due to Wood~\cite[Theorem~7]{Wood2005}, stating that $\qn(H\boxtimes P)\leqslant3\qn(H)+1$ for every graph $H$ and every path $P$.
The second is a consequence of a lemma of Dujmovi\'c et al.~\cite[Lemma~8]{DJMMUW2020}, stating that $\qn(X\boxtimes K_b)\leqslant b\qn(X)+\lfloor b/2\rfloor$ for any graph $X$ and positive integer $b$.
By combining these two bounds, we have $\qn(H\boxtimes P\boxtimes K_b) \leqslant 3b\,\qn(H)+\left\lfloor\tfrac32 b \right\rfloor$ for every graph $H$, every path $P$, and every positive integer $b$.
The third upper bound is due to Alam, Bekos, Gronemann, Kaufmann, and Pupyrev~\cite{ABGKP}, stating that every planar graph of treewidth at most $3$ has queue-number at most
$5$.
Hence $\qn(H\boxtimes P\boxtimes K_b) \leqslant 15b+\left\lfloor\tfrac32 b \right\rfloor \leqslant\frac{33b}{2}$ for every planar graph $H$ of treewidth at most 3, every path $P$, and every positive integer $b$. By Theorem~\ref{thm:product}, every $K_{3,t}$-minor-free graph $G$ is a subgraph of $H\boxtimes P\boxtimes K_{3(t-1)}$ for some planar $H$ with $\tw(H)\leqslant3$. 
Since queue-number is monotone, $\qn(G) \leqslant\frac{99(t-1)}{2}$.
\end{proof}

Better bounds are known for graphs on surfaces, which are special cases of $K_{3,t}$-minor-free graphs. 
Bekos, Gronemann, and Raftopoulou~\cite{BGR2023} claimed a bound of 42 for planar graphs, but Pupyrev~\cite{Pupyrev2026} identified a gap in their argument. Recently, Pupyrev~\cite{Pupyrev2026b} proved that planar graphs have queue-number at most $33$. For graphs of Euler genus $g$, the best queue-number bound is $4g+49$ (see \cite{DJMMUW2020}).

\subsection{Non-repetitive colourings}\label{sec:nonrep}

We now use Theorem~\ref{thm:product}  to show that the
non-repetitive chromatic number of $K_{3,t}$-minor-free graphs is $O(t)$. For a vertex colouring $c$ of a graph $G$, a sequence $v_1,\ldots,v_{2m}$ of vertices of $G$ is \defn{repetitively coloured} if $c(v_i)=c(v_{i+m})$ for every $i\in\{1,\ldots,m\}$.
A vertex colouring $c$ of $G$ is \defn{non-repetitive} if no path in
$G$ is repetitively coloured by $c$. The \defn{non-repetitive chromatic number} $\mathdefn{\pi(G)}$ of a graph $G$ is the minimum number of colours in a non-repetitive colouring of $G$.
Non-repetitive colourings were introduced by Alon, Grytczuk,
Ha{\l}uszczak, and Riordan~\cite{AGHR2002} as a generalisation of the classical square-free sequences of Thue~\cite{Thue1906}. See~\cite{Wood2021} for a survey.

Dujmovi\'c, Esperet, Joret, Walczak, and Wood~\cite{DEJWW2020} proved that
every proper minor-closed class has bounded non-repetitive chromatic number.
The bound for $K_{3,t}$-minor-free graphs that follows from their proof
is not explicit. We now prove a $O(t)$ bound, which is best possible up
to a constant factor since $\pi(K_{t+2})=t+2$. 

\begin{corollary}\label{cor:nonrep}
For every integer $t\geqslant2$, every $K_{3,t}$-minor-free graph $G$ satisfies
$$\pi(G)\leqslant768(t-1).$$
\end{corollary}

\begin{proof}
Dujmovi\'c et al.~\cite{DEJWW2020}, building on the work of K\"undgen and Pelsmajer~\cite{KP2008}, showed that $\pi(H\boxtimes P\boxtimes K_b)\leqslant4^{\tw(H)+1}\,b$ for every graph $H$, every path $P$, and every positive integer $b$. 
By Theorem~\ref{thm:product}, every $K_{3,t}$-minor-free graph is a subgraph of $H\boxtimes P\boxtimes K_{3(t-1)}$ for some graph $H$ with $\tw(H)\leqslant3$. 
Since $\pi$ is monotone, the result follows. 
\end{proof}

Better bounds are known for planar graphs and graphs of bounded Euler genus, which are special cases of $K_{3,t}$-minor-free graphs. 
Dujmovi\'c et al.~\cite{DEJWW2020} proved that $\pi(G)\leqslant768$ for every planar graph $G$, and that $\pi(G)\leqslant256\max\{2g,3\}$  for every graph $G$ of Euler genus $g$.

\subsection{Centred colourings}
\label{sec:p-centred}

We now use Theorem~\ref{thm:product} to bound the $p$-centred
chromatic number of $K_{3,t}$-minor-free graphs by $O_p(t)$.
For an integer $p\geqslant1$, a vertex colouring $c$ of a graph $G$ is
\defn{$p$-centred} if, for every non-empty connected subgraph $F$ of $G$,
either $|c(V(F))|>p$ or some colour under $c$ appears on exactly one
vertex of $F$.
The \defn{$p$-centred chromatic number} $\mathdefn{\chi_p(G)}$ of a graph $G$ is the minimum
number of colours in a $p$-centred colouring of $G$.

Centred colourings are important in graph sparsity theory. Ne\v{s}et\v{r}il and Ossona de Mendez~\cite{NOdM2008} showed that a graph class has bounded expansion if and only if its $p$-centred chromatic number is bounded for every $p$.  Pilipczuk and Siebertz~\cite{PS2021} used centred colourings to decide in time $2^{O(p\log p)}n^{O(1)}$ and polynomial space whether a $p$-vertex graph is a subgraph of an $n$-vertex graph in a fixed proper minor-closed class.

Hodor, La, Micek, and Rambaud~\cite[Corollary~1.7]{HLMR2026} proved that $\chi_p(G)\leqslant c_tp^3\log p$ for every $K_{3,t}$-minor-free graph $G$ and every $p\geqslant2$, where $c_t$ depends only on $t$. 
The constant $c_t$ in their proof is not explicit because it depends on the structure theorem of Robertson and Seymour.
For every fixed $p$, linear dependence on $t$ is necessary, since every $p$-centred colouring is proper, and thus  $\chi_p(K_{t+2})=t+2$.
We now prove that linear dependence on $t$ is also sufficient.

\begin{corollary}\label{cor:p-centred-k3t}
For all integers $t\geqslant3$ and $p\geqslant1$, every $K_{3,t}$-minor-free graph
$G$ satisfies
$$\chi_p(G)\leqslant 3(t-1)(p+1)
 \min\left\{\tbinom{p+3}{3},\,
 (p+1)\bigl(p\lceil\log_2(p+1)\rceil+2p+1\bigr)\right\}.$$
In particular, $\chi_p(G)=O(tp^3\log(p+1))$.
\end{corollary}

\begin{proof}
D\k{e}bski et al.~\cite[Lemma~8]{DFMS2021} proved that $\chi_p(H_1\boxtimes H_2)\leqslant\chi_p(H_1)\,\chi(H_2^p)$ for all graphs $H_1$ and $H_2$, where $H_2^p$ is the $p$-th power of $H_2$.
If $H_2=P\boxtimes K_b$ for a path $P$, then colouring the vertex $(p_j,a)$ of $H_2$ by the pair $(j\bmod(p+1),a)$, where $p_j$ is the $j$-th vertex of $P$, gives a proper colouring of $H_2^p$ with $b(p+1)$ colours.
Hence, for every graph $H$, every path $P$, and all integers $p,b\geqslant1$,
\begin{equation}
 \chi_p(H\boxtimes P\boxtimes K_b)
 \leqslant b(p+1)\chi_p(H).
\label{eq:p-centred-product}
\end{equation}
We use two estimates for $\chi_p(H)$.
First, Pilipczuk and Siebertz~\cite[Lemma~15]{PS2021} proved that every graph of treewidth at most $k$ has a $p$-centred colouring with at most
$\tbinom{p+k}{k}$ colours.
Second, the proof of~\cite[Theorem~6(iii)]{DFMS2021} shows that every planar graph $H$ of treewidth at most $3$ satisfies $\chi_p(H)\leqslant(p+1)\bigl(p\lceil\log_2(p+1)\rceil+2p+1\bigr)$ (see Sections~5.1 and~5.2 of~\cite{DFMS2021}).
By Theorem~\ref{thm:product}, every $K_{3,t}$-minor-free graph is a subgraph of $H\boxtimes P\boxtimes K_{3(t-1)}$, for some planar graph $H$ with $\tw(H)\leqslant3$.
Applying~\eqref{eq:p-centred-product} proves this result.    
\end{proof}

Better bounds are known for graphs of Euler genus $g$. D\k{e}bski, Felsner, Micek, and Schr\"oder~\cite[Theorems~1 and~2]{DFMS2021} proved the bounds $O(p^3\log(p+1))$ and $O(gp+p^3\log(p+1))$, respectively.

\subsection{Vertex rankings}\label{sec:vertex-ranking}

For an integer $\ell\geqslant1$, a colouring $c:V(G)\to\mathbb N$ of a
graph $G$ is an \defn{$\ell$-ranking} if, for every non-trivial path
$v_0,\ldots,v_p$ in $G$ with $1 \leq p\leqslant\ell$, either
$c(v_0)\neq c(v_p)$ or $c(v_i)>c(v_0)$ for some
$i\in\{1,\ldots,p-1\}$.
The \defn{$\ell$-ranking number} $\mathdefn{\chi_{\ell\text{-vr}}(G)}$ of a graph
$G$ is the minimum number of colours in an $\ell$-ranking of $G$.
Thus $1$-rankings are exactly proper colourings, and the minimum number
of colours in a colouring that is an $\ell$-ranking for every $\ell$ equals
the treedepth of $G$.

\begin{corollary}
For all integers $t\geqslant3$ and $\ell\geqslant2$, every $n$-vertex $K_{3,t}$-minor-free graph $G$ satisfies
$$\chi_{\ell\text{-vr}}(G) =O\!\left(t\,\ell^3(\log\ell)^3 \frac{\log n}{\log\log\log n}\right).$$
\end{corollary}

\begin{proof}
Theorem~\ref{thm:product} gives $G\subsetsim H\boxtimes P\boxtimes K_{3(t-1)}$ for some path $P$ and planar graph $H$ with $\tw(H)\leqslant3$; deleting unused vertices ensures that $|V(H)|\leqslant n$.
Thus
\cite[Theorem~2 and Section~4.4]{BDJM2022} gives
$\chi_{\ell\text{-vr}}(H) =O(\ell^2(\log\ell)^3\log n/\log\log\log n)$.
Moreover, \cite[Lemma~16 and Observation~17]{BDJM2022} imply
$$\chi_{\ell\text{-vr}}(H\boxtimes P\boxtimes K_b) \leqslant b(\ell+1)\chi_{\ell\text{-vr}}(H),$$
which proves this result. %~\eqref{eq:ranking-k3t}.
\end{proof}

For each fixed $\ell\geqslant2$, the bound is
$O_\ell(t\log n/\log\log\log n)$.
Earlier product structure results~\cite[Appendix~A, Theorem~29]{ISWarxiv},
combined with bounded layered treewidth~\cite{DMW2017}, give the same
dependence on $n$, but with an unspecified dependence on $t$.
The dependence on $n$ is optimal for every fixed $t\geqslant3$ and
$\ell\geqslant2$, since the planar examples
in~\cite[Theorem~1]{BDJM2022} require
$\Omega(\log n/\log\log\log n)$ colours even for a $2$-ranking.

\subsection{Twin-width}\label{sec:twinwidth}

We now combine Theorem~\ref{thm:product} with a bound on neighbourhood traces to prove that the twin-width of
$K_{3,t}$-minor-free graphs is $O(t^2)$.
A \defn{contraction sequence} $(\mathcal P_0,\ldots,\mathcal P_m)$
of a non-empty graph $G$ is a sequence of partitions of $V(G)$ such
that $\mathcal P_0$ consists of singletons, $\mathcal P_m=\{V(G)\}$,
and, for each $i\in\{1,\ldots,m\}$, the partition $\mathcal P_i$ is
obtained from $\mathcal P_{i-1}$ by merging exactly two parts.
For a partition $\mathcal P$ of $V(G)$, the \defn{red graph}
$\mathdefn{R_{\mathcal P}}$ is the graph with vertex set $\mathcal P$ in which distinct parts $A,B\in\mathcal P$
are adjacent if and only if some vertex of $A$ is adjacent to some vertex
of $B$ and some vertex of $A$ is non-adjacent to some vertex of $B$.
The \defn{twin-width} $\mathdefn{\operatorname{tww}(G)}$ of a graph $G$ is the minimum, over all
contraction sequences of $G$, of the largest maximum degree of a red
graph of a partition in the sequence.
Twin-width was introduced by Bonnet, Kim, Thomass\'e, and
Watrigant~\cite{BKTW2022}, who showed that first-order model checking is
fixed-parameter tractable on graphs given with a contraction sequence of
bounded width.

For planar graphs, the first bounds on twin-width were huge~\cite{BKRT2022,BKTW2022}.
Bonnet, Kwon, and Wood~\cite{BKW2026} then used product structure to prove the bound $583$, improved by 
Jacob and Pilipczuk~\cite{JP2022} to $183$, and to $8$ by  
Hlin\v{e}n\'y and Jedelsk\'y~\cite{HJ2025}. Kr\'a\v{l} and Lamaison~\cite{KL2025} constructed a planar graph with
twin-width $7$. Bonnet, Kwon, and Wood in fact proved that planar graphs have bounded
reduced bandwidth, which is a stronger property.

The \defn{bandwidth} of a graph $G$ is the minimum, over all bijections
$\varphi:V(G)\to\{1,\ldots,|V(G)|\}$, of the maximum of
$|\varphi(x)-\varphi(y)|$ over all edges $xy$ of $G$.
The \defn{reduced bandwidth} $\mathdefn{\operatorname{bw}^{\downarrow}(G)}$ of $G$,
introduced by Bonnet, Kwon, and Wood~\cite{BKW2026}, is defined in the
same way as twin-width, using the bandwidth of each red graph in place
of its maximum degree.
Since the maximum degree of a graph is at most twice its bandwidth,
$\operatorname{tww}(G)\leqslant2\operatorname{bw}^{\downarrow}(G)$.
Conversely, Bonnet, Kwon, and Wood~\cite[Section~6]{BKW2026} observed that
reduced bandwidth is not bounded by any function of twin-width, since
every infinite class of bounded-degree expanders has unbounded reduced
bandwidth, whereas some classes of bounded-degree expanders have
twin-width at most $6$.

For a graph $G$, a set $X\subseteq V(G)$, and a vertex $v\in V(G)\setminus X$, the \defn{neighbourhood trace} of $v$ on $X$ is the set $N_G(v)\cap X$.
Let
$$\mathdefn{\nu_G(X)}:=
 \bigl|\{N_G(v)\cap X:v\in V(G)\setminus X\}\bigr|$$
be the number of distinct neighbourhood traces on $X$.
The parameter $\nu_G(X)$ equals the number $\pi^1_G(X)$ of distinct
distance-$1$ profiles on $X$ used in~\cite{BKW2026}.

The next lemma is the form of the contraction bound of Bonnet, Kwon,
and Wood~\cite{BKW2026} that we need.
Twin-width and reduced bandwidth are not monotone under taking subgraphs,
which is why the lemma considers traces in $G$.

\begin{lemma}
\label{lem:three-factor-twinwidth}
Let $k,c,q$ be positive integers with $q\geqslant c(k+1)$.
Let $G$ be a graph with $G\subsetsim H\boxtimes P\boxtimes K_c$ for some graph $H$ with $\tw(H)\leqslant k$ and some path $P$. 
If $\nu_G(X)\leqslant q$ for every set $X\subseteq V(G)$ with $|X|\leqslant3c(k+1)$, then
$$\operatorname{bw}^{\downarrow}(G)\leqslant4q-2
 \quad\text{and}\quad
 \operatorname{tww}(G)\leqslant5q-2.
$$
\end{lemma}
\begin{proof}
Let $\beta:=c(k+1)$.
Replace each bag $B$ of a tree-decomposition of $H$ of width at most $k$
by $B\times V(K_c)$.
The resulting bags form a tree-decomposition of $H\boxtimes K_c$ in
which every bag has at most $\beta$ vertices.
Thus $G\subsetsim(H\boxtimes K_c)\boxtimes P$ and
$\tw(H\boxtimes K_c)\leqslant\beta-1$, so $G$ has row-treewidth at
most $\beta-1$.
The case $r=1$ of~\cite[Lemma~20]{BKW2026}, with row-treewidth at most
$\beta-1$ and $\pi^*=q$, requires $\nu_G(X)\leqslant q$ for every set
$X$ with $|X|\leqslant3\beta$, and concludes that
$\operatorname{bw}^{\downarrow}(G)\leqslant4q-2$ and
$\operatorname{tww}(G)\leqslant5q-2$.
The proof of~\cite[Lemma~20]{BKW2026} applies~\cite[Lemma~19]{BKW2026}
with $q$ as the parameter of a $(\beta-1,q)$-rooted
tree-decomposition, which must satisfy $q\geqslant\beta$.
This is our assumption $q\geqslant c(k+1)$.
Such a rooted tree-decomposition of $H\boxtimes K_c$ is obtained from the bags $B\times V(K_c)$ above by attaching an empty root bag, since then every bag has at most $\beta\leqslant q$ vertices.
\end{proof}

We bound the neighbourhood traces using an edge bound for degenerate graphs.
For a non-negative integer $d$, a graph $G$ is \defn{$d$-degenerate} if
every non-empty subgraph $H$ of $G$ has a vertex $v\in V(H)$ with
$\deg_H(v)\leqslant d$.
For integers $d,x\geqslant 0$, define
\[
 \mathdefn{M_d(x)}:=\sum_{j=0}^{x-1}\min\{d,j\},
\]
so that $M_d(0)=0$.
Every $d$-degenerate graph on $x$ vertices has at most $M_d(x)$ edges,
since deleting a vertex of degree at most $d$ from a graph with $j+1$
vertices removes at most $\min\{d,j\}$ edges.
For $x\geqslant d+1$, the sum evaluates to
\[
 M_d(x)=dx-\tbinom{d+1}{2}.
\]

We  use the following result of Chen, Egawa, Kawarabayashi, Mohar, and Ota~\cite{CEKMO2011}.

\begin{lemma}[{\cite[Theorem~6]{CEKMO2011}}]\label{lem:incidence}
Let $t\geqslant3$, and let $G$ be a $K_{3,t}$-minor-free bipartite graph with parts $A$ and $B$. If $A\neq\varnothing$ and every vertex of $A$ has degree at least $3$, then $|A|\leqslant(t-1)(|B|-2)$.
\end{lemma}

\begin{lemma}\label{lem:linear-neighbourhoods}
Let $t\geqslant3$.
If $G$ is $K_{3,t}$-minor-free and $X\subseteq V(G)$, then $\nu_G(X)\leqslant1+|X|+M_{6t-7}(|X|)+(t-1) \cdot \max\{|X|-2,0\}$. 
In particular, $\nu_G(X)\leqslant1+7(t-1)|X|-2(t-1)$ if $|X|\geqslant3$.
\end{lemma}

\begin{proof}
Let $S:=\{N_G(v)\cap X: v\in V(G)\setminus X\}$.
So $\nu_G(X)=|S|$. There is at most one member of $S$ of size 0, and there are at most $|X|$ members of $S$ of size 1.

We now bound the number of members of $S$ of size 2.
For each $W \in S$ with $|W|=2$, choose a representative $v_W \in V(G) \setminus X$ such that $W=N_G(v_W)\cap X$.
Keep the two edges that join each representative $v_W$ to the corresponding $W$, and delete every other edge and every vertex outside $X$ that is not a representative.
Then contract one of the two remaining edges at each representative.
The result is a minor $F$ of $G$ with vertex set $X$.
Since distinct representatives correspond to distinct members of $S$, we know that $F$ is simple, and the edges of $F$ correspond bijectively to the members of $S$ of size 2. 
It follows from a result of Dujmovi\'c, Morin, and Wood~\cite[Lemma~8]{DMW2017} that every graph of layered treewidth at most $\ell$ is $(3\ell-1)$-degenerate.
Since $F$ is $K_{3,t}$-minor-free, Theorem~\ref{thm:layered} gives $\ltw(F)\leqslant 2(t-1)$.
Hence $F$ is $(6t-7)$-degenerate and has at most $M_{6t-7}(|X|)$ edges.
So there are at most $M_{6t-7}(|X|)$ members of $S$ of size 2.

When $|X| \leq 2$, we have shown that $|S| \leq 1+|X|+M_{6t-7}(|X|)$.
So we may assume $|X| \geq 3$.

We now bound the number of members of $S$ of size at least 3.
Let $A$ be the set of vertices outside $X$ that have at least three neighbours in $X$. %, and suppose that $x\geqslant3$.

We claim that $|A|\leqslant (t-1)(|X|-2)$. 
This is trivial if $A=\varnothing$, and otherwise follows from Lemma~\ref{lem:incidence}, applied to the bipartite subgraph of $G$ that consists of the edges between $A$ and $X$.

Therefore, $|S| \leqslant 1+|X|+M_{6t-7}(|X|) + |A| \leqslant 1+|X|+M_{6t-7}(|X|) + (t-1)(|X|-2)$.
The estimate $M_d(x)\leqslant dx$ for any $d$ and $x$ then gives $\nu_G(X) \leqslant 1+7(t-1)|X|-2(t-1)$.
\end{proof}

\begin{theorem}\label{thm:quadratic-twinwidth}
For every integer $t\geqslant3$, every $K_{3,t}$-minor-free graph $G$ satisfies
\begin{align*}
 \operatorname{bw}^{\downarrow}(G)&\leqslant936(t-1)^2+4(t-1)+2
 \quad\text{and}\\
 \operatorname{tww}(G)&\leqslant1170(t-1)^2+5(t-1)+3.
\end{align*}
\end{theorem}
\begin{proof}
Let $a:=t-1$ and $q:=234a^2+a+1$. 
By Theorem~\ref{thm:product}, $G\subsetsim H\boxtimes P\boxtimes K_{3a}$,
where $P$ is a path and $\tw(H)\leqslant3$.
We apply Lemma~\ref{lem:three-factor-twinwidth} with $c=3a$ and $k=3$,
so that the lemma requires trace bounds for sets of size at most
$m:=3\cdot3a\cdot4=36a$. 
Since $m\geqslant6a$, the formula $M_{6a-1}(m)=(6a-1)m-\tbinom{6a}{2}$
applies.
So, for every set $X$ with $|X|\leqslant m$,
Lemma~\ref{lem:linear-neighbourhoods} gives
$\nu_G(X) \leqslant1+m+(6a-1)m-\tbinom{6a}{2}+a(m-2) =1+7am-18a^2+a =234a^2+a+1=q$. Since $q\geqslant12a=3a(3+1)$, 
Lemma~\ref{lem:three-factor-twinwidth} is applicable, implying 
$\operatorname{bw}^{\downarrow}(G)\leqslant4q-2=936a^2+4a+2$ and
$\operatorname{tww}(G)\leqslant5q-2=1170a^2+5a+3$.
\end{proof}

All previous twin-width bounds for $K_{3,t}$-minor-free graphs were super-exponential~\cite{BD2023,BKTW2022} or depended on the graph minor structure theorem~\cite{BKW2026}. Theorem~\ref{thm:quadratic-twinwidth} improves these bounds to an explicit quadratic function of $t$. A $\Omega(t)$ lower bound also holds.
Ahn, Hendrey, Kim, and Oum~\cite[Theorem~1.4]{AHKO2022} proved that the
Paley graph of prime-power order $q\equiv1\pmod4$ has twin-width
$(q-1)/2$.
For $t\geqslant3$, let $q:=5^j$ be the largest power of $5$ with
$j\geqslant1$ and $q\leqslant t+2$.
Since $5^j\equiv1\pmod4$, the Paley graph of order $q$ exists, and it is
$K_{3,t}$-minor-free because $q<t+3$.
By the maximality of $j$, we have $5q>t+2$, so the twin-width of this
Paley graph is $(q-1)/2>(t-3)/10$.

For graphs of Euler genus $g$, stronger bounds are known.
Kr\'a\v{l}, Pek\'arkov\'a, and \v{S}torgel~\cite{KPS2024} proved that such
graphs have twin-width at most $18\sqrt{47g}+O(1)$, and Bonnet, Kwon, and
Wood~\cite[Theorem~23]{BKW2026} proved that they have reduced bandwidth at
most $164g+466$.

\section{Induced product structure}\label{sec:induced-product}

This section proves our results on induced graph product structure. 
Section~\ref{sec:induced-upper} proves Theorem~\ref{thm:induced-product-main_intro}, Section~\ref{sec:induced-lower} shows that the exponential dependence in~\eqref{eq:induced-HJ} is unavoidable, and Section~\ref{sec:induced-twins} considers a third complete factor.

For graphs $G$ and $H$, a \defn{homomorphism} of $G$ in $H$ is a map $\phi:V(G)\to V(H)$ such that $\phi(x)\phi(y)\in E(H)$ for every edge $xy$ of $G$.
A homomorphism $\phi$ is \defn{induced} if $\phi(x)\phi(y)\notin E(H)$ for all distinct non-adjacent vertices $x,y$ of $G$.
Thus $G\subsetsim H$ if and only if there exists an injective homomorphism from $G$ to $H$, and $G\ind H$ if and only if there exists an injective induced homomorphism from $G$ to $H$.

\subsection{Upper bound for \texorpdfstring{$K_{3,t}$}{K3t}-minor-free graphs}\label{sec:induced-upper}

The following is a more precise form of Theorem~\ref{thm:induced-product-main_intro}.

\begin{theorem}\label{thm:induced-product-main}
For every integer $t\geqslant3$, every $K_{3,t}$-minor-free graph $G$ is
isomorphic to an induced subgraph of $H\boxtimes P$, where $P$ is a path and
\[
 \tw(H)\leqslant63684(t-1)^2-1.
\]
If $G$ is connected and $(L_0,\ldots,L_\ell)$ is a prescribed BFS
layering of $G$, then $P$ can be taken to be $(0,1,\ldots,\ell)$, with every vertex of $L_i$ having path coordinate~$i$.
\end{theorem}

\begin{proof} 
We may assume $G$ is connected since for disconnected $G$, apply the construction separately to each component, with path coordinates in a common path, and take the disjoint union of the resulting graphs $H$, which has the same treewidth bound.

Fix the prescribed BFS layering $(L_0,\ldots,L_\ell)$, and choose a BFS spanning tree $T$, rooted at the root of this layering.
By Theorem~\ref{thm:tree}, there exists a planar graph $H_0$ with $\tw(H_0)\leqslant3$ and a family ${\mathcal P}_h$ consisting of at most $3(t-1)$ pairwise vertex-disjoint vertical paths of $T$ for each $h \in V(H_0)$ such that $G$ has an $H_0$-partition $(W_h:h\in V(H_0))$, in which each part $W_h$ is the union of the members of ${\mathcal P}_h$. 
Let $\mathcal P:=\bigcup_{h \in V(H_0)} {\mathcal P}_h$.
By~\eqref{eq:bfs-paths}, each path in $\mathcal P$ meets each layer in at most one vertex.

Since $\tw(H_0)\leqslant3$, we know $H_0$ is 3-degenerate, so there is an ordering of $V(H_0)$ in which each vertex has at most three later neighbours.
Order the paths of $\mathcal P$ so that, whenever $h$ precedes $h'$ in this
ordering of $V(H_0)$, every path in $\mathcal P_h$ precedes every path in
$\mathcal P_{h'}$, and order the paths within each family $\mathcal P_h$
arbitrarily.
For $A\in\mathcal P$, let $\mathcal R(A)$ be the set of paths later than
$A$ that contain a neighbour of some vertex of $A$.
For $h\in V(H_0)$, let $\mathcal F_h$ be the family that consists of the paths
in $\mathcal P_h$ and the paths in $\mathcal P_{h'}$ for every neighbour
$h'$ of $h$ that is later than $h$.
Since $h$ has at most three later neighbours, $|\mathcal F_h|\leqslant 12(t-1)$.
The $H_0$-partition property and the ordering of the path families give
$\mathcal R(A)\subseteq\mathcal F_h$ for every $A\in\mathcal P_h$.

Traverse each path $A\in\mathcal P$ in increasing layer order, repeatedly
removing the shortest non-empty initial subpath $D$ of the remaining part
of $A$ such that at least three paths in $\mathcal R(A)$ contain a
neighbour of a vertex in $D$, until no such subpath exists.
The removed subpaths are called \defn{blocks}.
An \defn{interval} is a non-empty path that either is obtained from a
block by deleting its last vertex, or is the part of $A$ that remains at
the end.
By the choice of the blocks, for each interval $I$ on $A$, at most two
paths in $\mathcal R(A)$ contain a neighbour of a vertex in $I$.
The intervals and the last vertices of the blocks partition $V(A)$.

For every block $D$, let $A_D$ be the path in ${\mathcal P}$ containing $D$.

For every $h\in V(H_0)$, let $b_h$ be the number of blocks with $A_D \in {\mathcal P}_h$. 

\medskip

\noindent{\bf Claim 1:} For every $h \in V(H_0)$, $b_h \leqslant 81(t-1)^2$.

\begin{proof}
Fix $h \in V(H_0)$.
For each block $D$ with $A_D \in {\mathcal P}_h$, choose a set $S_D$ of three distinct paths in $\mathcal R(A_D)$, each containing a neighbour of a vertex of $D$.
These three paths in $S_D$ belong to $\mathcal F_h$ and differ from $A_D$. 

Select a random subfamily of $\mathcal F_h$ by including each path of $\mathcal F_h$ independently with probability $\tfrac23$. A block $D$ with $A_D \in {\mathcal P}_h$ is \defn{retained} if $A_D$ is not selected and all three paths in $S_D$ are selected.
Since $\mathcal P_h\subseteq\mathcal F_h$, these four paths are distinct
members of $\mathcal F_h$, and so each block is retained with
probability $\tfrac13(\tfrac23)^3=\tfrac{8}{81}$. 

Contract each selected path to a vertex of a set $Y$, and contract each retained block to a vertex of a set $X$.
Delete all other vertices, and all edges with both ends in $X$ or both ends in $Y$.
The resulting bipartite graph with parts $X$ and $Y$ is a minor of $G$, and is therefore $K_{3,t}$-minor-free.
Every vertex of $X$ is adjacent to the three selected paths chosen for
its block, so it has at least three neighbours in $Y$.

By Lemma~\ref{lem:incidence}, $|X|\leqslant (t-1)|Y|$ for every random selection (trivially if $X=\emptyset$).
Taking expectations gives $ \tfrac{8}{81}b_h=\mathbb E|X| \leqslant (t-1) \cdot \mathbb E|Y| \leqslant \tfrac23 (t-1)|\mathcal F_h|$. 
It follows that $b_h \leqslant \tfrac{27}{4}(t-1)|\mathcal F_h|\leqslant 81(t-1)^2$.
\end{proof}

We now assign a label to each vertex of $G$. These labels will be the vertices of $H$.

For every $v \in V(G)$, let $i_v$ be the nonnegative integer with $v \in L_{i_v}$, let $r(v):=i_v \bmod 3$, and let $A_v$ be the path in ${\mathcal P}$ with $v \in V(A_v)$; for every path $B \in {\mathcal P}$ later than $A_v$, let $S_B(v):=\{j\bmod3: vy\in E(G)\text{ for some }y\in B\cap L_j\}$; note that if $v$ is contained in an interval, then $S_B(v)=\emptyset$ for all but at most two paths $B$.
For every $v \in V(G)$ contained in an interval $I_v$, define the label of $v$ as consisting of $I_v$, $r(v)$, and the sets $S_B(v)$ for all $B$ later than $A_v$.
Note that no two vertices in different intervals receive the same label.
For each interval $I$ on a path $A$, there are at most two paths $B$ later than $A$ for which $S_B(v)\neq\varnothing$ for some $v\in V(I)$.
Since each $S_B(v)$ is a subset of $\{0,1,2\}$, at most $3\cdot8^2=192$ distinct labels occur on $I$.
For every $v \in V(G)$ that is the last vertex of a block, define the label of $v$ as consisting of $v$, $r(v)$, and the sets $S_B(v)$ for all $B$ later than $A_v$.

Note that for every label $\lambda$, there exists a unique path $A_\lambda$ of $\mathcal P$ that contains all vertices having label $\lambda$; let $r(\lambda)$ be the number $r(v)$ for any vertex $v$ having label $\lambda$; for every path $B$ later than $A_\lambda$, let $S_B(\lambda)=S_B(v)$ for any vertex $v$ having label $\lambda$.

\medskip

\noindent{\bf Claim 2:} For every $h \in V(H_0)$, the number of labels used on vertices in $W_h$ is at most $3(t-1)(5211(t-1)+192)$.

\begin{proof}
On each path in $\mathcal P_h$, there is at most one more interval than there are blocks.
Hence for every $h \in V(H_0)$, there are at most $b_h+3(t-1)$ intervals on the paths in $\mathcal P_h$, and exactly $b_h$ vertices of $W_h$ are the last vertex of a block.
Hence, for every $h \in V(H_0)$, Claim 1 implies that the number of labels used on vertices in $W_h$ is at most $192(b_h+3(t-1))+b_h \leqslant 3(t-1)(5211(t-1)+192)$. 
\end{proof}

Construct the graph $H$ with one vertex for each label used.
Make all the labels used on the same path $A\in\mathcal P$ pairwise
adjacent in $H$.
For distinct paths $A,B\in\mathcal P$ with $A$ earlier than $B$, join a
label $\lambda$ used on $A$ to a label $\mu$ used on $B$ exactly when
$r(\mu)\in S_B(\lambda)$.
There are no other edges.

\medskip

\noindent{\bf Claim 3:} $\tw(H) \leqslant 63684(t-1)^2-1$.

\begin{proof}
We first show that every edge of $H$ joins labels used on the same part of the $H_0$-partition or on two parts indexed by adjacent vertices of $H_0$.
For labels on the same path, this is immediate.
For labels $\lambda$ and $\mu$ on distinct paths $A$ and $B$, where $A$ is earlier, the set $S_B(\lambda)$ is non-empty, and so some edge of $G$ joins $A$ and $B$.

Replace each $h$ in every bag of a tree-decomposition of $H_0$ of width at most $3$ by all labels used on $W_h$.
Since each label is used on only one part, this gives a tree-decomposition of $H$.
By Claim 2, $\tw(H) \leqslant 4 \cdot 3(t-1)(5211(t-1)+192)-1 =62532(t-1)^2+2304(t-1)-1\leqslant63684(t-1)^2-1$, where the last inequality follows from $t-1 \geq 2$.
\end{proof}

For every $v \in V(G)$, let $\lambda(v)$ be the label of $v$, and define $\varphi(v):=(\lambda(v),i_v)$.
Let $P$ be the path $(0,1,\ldots,\ell)$. %, let $\lambda(x)$ denote the label of $x$, and define $\varphi(x):=(\lambda(x),i)$ for each $x\in L_i$. 
So $\varphi$ is a function from $V(G)$ to $V(H \boxtimes P)$.
Since two vertices with the same label lie on the same path of $\mathcal P$, and this path meets each layer at most once, we know that $\varphi$ is injective.

To prove this theorem, it suffices to show that $\varphi$ is an induced homomorphism from $G$ to $H \boxtimes P$.

%We now show that $\varphi$ preserves edges and non-edges.
%Consider distinct vertices $x\in A\cap L_i$ and $y\in B\cap L_j$.
Let $x,y$ be distinct vertices of $G$.
If $|i_x-i_y|>1$, then $x$ and $y$ are non-adjacent in $G$, and $\varphi(x)$ and $\varphi(y)$ are non-adjacent in $H \boxtimes P$.
So we may assume $|i_x-i_y|\leqslant1$.

We first assume $A_x=A_y$.
Then $|i_x-i_y|=1$.
Since $A_x$ is a vertical path of the BFS tree $T$, the vertices $x$ and $y$ are consecutive on $A_x$, and hence are adjacent in $G$.
Note that $r(x) \neq r(y)$, so their labels are distinct adjacent vertices of $H$, and $\varphi(x)$ and $\varphi(y)$ are adjacent.

Hence we may assume $A_x \ne A_y$, and exchange $x$ and $y$ if necessary so that $A_x$ is earlier than $A_y$.
Then $\varphi(x)$ and $\varphi(y)$ are adjacent exactly when $(i_y \bmod 3) \in S_{A_y}(x)$.
If $xy\in E(G)$, then $(i_y \bmod 3) \in S_{A_y}(x)$ by definition, so $\varphi(x)$ and $\varphi(y)$ are adjacent in $H \boxtimes P$.

Hence we may assume $xy \not \in E(G)$ and show $\varphi(x)$ and $\varphi(y)$ are non-adjacent.
Suppose to the contrary that $\varphi(x)$ and $\varphi(y)$ are adjacent.
So $(i_y \bmod 3) \in S_{A_y}(x)$.
Hence $x$ has a neighbour $y'\in V(A_y)$ with $i_{y'} \equiv i_y$ (mod 3). Every neighbour of $x$ lies in $L_{i_x-1}\cup L_{i_x} \cup L_{i_x+1}$, and these three indices, one of which is $i_y$, have different residues modulo 3.
Thus $y'\in L_{i_y}$.
Since $A_y$ meets $L_{i_y}$ in at most one vertex, $y'=y$.
So $xy \in E(G)$, a contradiction.
\end{proof}

\subsection{An exponential lower bound}\label{sec:induced-lower}

This section  proves Theorem~\ref{thm:induced-exponential_intro}, showing that the exponential dependence in~\eqref{eq:induced-HJ} is unavoidable. 
For a tree-decomposition $(B_x:x\in V(T))$ of a graph $H$ and a vertex
$z\in V(H)$, let $\mathdefn{T_z}$ be the subtree of $T$ induced by the nodes $x$ with $z\in B_x$. 
For an injective induced homomorphism $\phi$ from a graph $G$ to $H\boxtimes P$, where $H$ is a graph and $P$ is a path, write $\phi(v)=(\mathdefn{\pi(v)},\mathdefn{p(v)})$, and call $\pi(v)$ and $p(v)$ the \defn{$H$-coordinate} and the \defn{path coordinate} of $v$.
We index the vertices of $P$ by consecutive integers, so that $|p(x)-p(y)|\leqslant1$ for every edge $xy$ of $G$.

\begin{lemma}\label{lem:induced-bag}
Let $b\geqslant1$ and $d,w\geqslant0$ be integers with $b>(d+1)(w+1)$.
Let $G$ be a connected graph of diameter at most $d$, and let
$A\subseteq V(G)$.
Let $\phi=(\pi,p)$ be an injective induced homomorphism from $G$ to $H\boxtimes P$ for some graph $H$ with $\tw(H) \leq w$ and path $P$, and let $(B_x:x\in V(T))$ be a tree-decomposition of $H$ of width at most $w$.
If $Z_1,\ldots,Z_b$ are pairwise vertex-disjoint connected subgraphs of $G-A$ such that every vertex in $A$ has a neighbour in each $Z_j$, then $\pi(A)\subseteq B_x$ for some $x\in V(T)$.
\end{lemma}

\begin{proof}
We may assume that $A\neq\emptyset$.
Since $G$ is connected with diameter at most $d$, the path coordinates
of the vertices of $G$ take at most $d+1$ values.
Since $\phi$ is injective,
\begin{equation}\label{eq:induced-fibre}
 |\pi^{-1}(z)|\leqslant d+1\qquad\text{for every }z\in V(H).
\end{equation}
Suppose that $T_z$ and $T_{z'}$ are disjoint for some
$z,z'\in\pi(A)$.
Let $xy$ be an edge of a shortest path in $T$ from $T_z$ to $T_{z'}$,
and let $S:=B_x\cap B_y$.
Then $x$ and $y$ do not both belong to $T_z$, and do not both belong to
$T_{z'}$, so $z,z'\notin S$.
Moreover, $T_z$ and $T_{z'}$ lie in different components of $T-xy$.
Every vertex of $H-S$ has its subtree in one component of $T-xy$, and
the ends of each edge of $H$ lie in a common bag, so $S$ separates $z$
and $z'$ in $H$.
By~\eqref{eq:induced-fibre}, at most $(d+1)|S|\leqslant(d+1)(w+1)<b$
vertices of $G$ have their $H$-coordinate in $S$.
Since $Z_1,\ldots,Z_b$ are pairwise vertex-disjoint, there is an index
$j$ such that $\pi(V(Z_j))\cap S=\emptyset$.
Adjacent vertices of $G$ have equal or adjacent $H$-coordinates, so
$H[\pi(V(Z_j))]$ is connected, since $Z_j$ is connected.
Since every vertex of $A$ has a neighbour in $Z_j$, each of $z$ and
$z'$ is equal or adjacent to a vertex of $\pi(V(Z_j))$.
Hence $H[\pi(V(Z_j))\cup\{z,z'\}]$ is a connected subgraph of $H-S$
that contains $z$ and $z'$, which is a contradiction.
Therefore the subtrees $T_z$ with $z\in\pi(A)$ pairwise intersect.
The Helly property says that every finite family
of pairwise intersecting subtrees of a tree has a common node.
Thus, these subtrees  $T_z$ with $z\in\pi(A)$  have a common node $x$, and
$\pi(A)\subseteq B_x$.
\end{proof}

We now construct the graph $G_k$ for $k\geqslant2$, which will be used to prove Theorem~\ref{thm:induced-exponential_intro}.
For a positive integer $n$, let $\mathdefn{[n]}:=\{1,\ldots,n\}$, and let $\mathdefn{P_n}$ be
the path $(1,2,\dots,n)$. 
In the rest of this section, when $k\geqslant2$ is fixed, we let
\[
 \begin{aligned}
 a&:=k-1, & R&:=8^a, & m&:=35a^2,\\
 N&:=R^m, & L&:=3N+2, & b&:=(L+4)R.
 \end{aligned}
\]
Thus $R=2^{3a}$ is the number of binary sequences of length $3a$, and
$N=2^{3am}$ is the number of binary matrices with $m$ rows and $3a$
columns.
Let $D_1,\ldots,D_N$ be the binary matrices with row set $[m]$ and column set $\{-1,0,1\}\times[a]$.

Let $C:=\{c_1,\ldots,c_a\}$ be the vertex set of $K_a$.
Take $m$ pairwise vertex-disjoint stars, all disjoint from $C$, where
the $j$-th star has centre $v_j$ and leaves $w_{j,1},\ldots,w_{j,b}$.
Let $M$ be the graph obtained from the union of $C$ and these stars by adding edges such that every vertex in $C$ is adjacent to all other vertices in $M$.
We construct a spanning subgraph $G_k$ of $M\boxtimes P_L$ with $E(G_k)=E_c \cup E_w \cup E_w' \cup E_{vc}$, where $E_c,E_w,E_w',E_{vc}$ are defined as follows.
For $i\in[L]$, write
\[
 c_r^i:=(c_r,i),\qquad
 v_j^i:=(v_j,i),\qquad
 w_{j,\beta}^i:=(w_{j,\beta},i).
\]
The set $\mathdefn{C^i}:=\{c_r^i:r\in[a]\}$ is the \defn{core} in layer $i$, and the vertices $v_j^1,\ldots,v_j^L$ form \defn{test column}~$j$.
Let 
\begin{align*}
    E_c & = \{c_r^ic_{r'}^{i'}: i,i'\in[L],\ r,r'\in[a],\ |i-i'|\leqslant 1,\ (i,r)\neq(i',r')\},\\
E_w & = \{w_{j,\beta}^iw_{j,\beta}^{i+1}: j \in [m], \beta \in [b], i \in [L-1]\},\\
E_w' & = \{w_{j,\beta}^ic_r^i, w_{j,\beta}^iv_j^i: j \in [m], \beta \in [b], i \in [L], r \in [a]\}, \text{ and}\\
E_{vc} & = \{v_j^{3q+1}c_r^{3q+1+\delta}: q \in [N], j \in [m], \delta \in \{-1,0,1\}, r \in [a], D_q(j,(\delta,r))=1\}.
\end{align*}
Edges in $E_w$ form the \defn{private paths} $\mathdefn{W_{j,\beta}}:=(w_{j,\beta}^1,\dots,w_{j,\beta}^L)$ for each $j \in [m]$ and $\beta \in [b]$.
Note that $E_c$ shows that distinct core vertices are adjacent in $G_k$ if and only if their layers are equal or consecutive.

For every $q \in [N]$, the \defn{block} for $D_q$ consists of the layers $3q$, $3q+1$ and $3q+2$.
These blocks are pairwise disjoint.

\begin{lemma}\label{lem:induced-construction}
For every integer $k\geqslant2$, the graph $G_k$ is connected, has
diameter at most $L+3$, and satisfies $\rtw(G_k)\leqslant k$.
\end{lemma}

\begin{proof}
We first define a tree-decomposition of $M$.
For each $j\in[m]$ and $\beta\in[b]$, let $C\cup\{v_j,w_{j,\beta}\}$ be a bag.
For each $j\in[m]$, join the bags $C\cup\{v_j,w_{j,1}\},\ldots,C\cup\{v_j,w_{j,b}\}$ into a path. Add a single bag $C$ and join it to one end of each of these $m$ paths. 
This defines a tree-decomposition of $M$ in which every bag has at most $a+2=k+1$ vertices, so $\tw(M)\leqslant k$.
Since $G_k$ is a subgraph of $M\boxtimes P_L$, we have $\rtw(G_k)\leqslant k$.

Every vertex in layer $i$ is at distance in $G_k$ at most 2 from $c_1^i$.
Indeed, each core vertex in layer $i$ and each vertex $w_{j,\beta}^i$ is equal or adjacent to $c_1^i$, and $v_j^iw_{j,1}^ic_1^i$ is a path.
Since $c_1^1c_1^2\cdots c_1^L$ is a path, any two vertices in layers
$i$ and $i'$ are at distance at most $2+|i-i'|+2\leqslant L+3$.
In particular, $G_k$ is connected.
\end{proof}

\begin{lemma}\label{lem:induced-domains}
Let $k\geqslant2$, let $\phi=(\pi,p)$ be an injective induced homomorphism from $G_k$ to $H\boxtimes P$ for some graph $H$ and path $P$, and let $s:=\tw(H)+1$.
Let $X:=\{\pi(c_r^i):i\in[L],\ r\in[a]\}$ and $Y_j:=\{\pi(v_j^i):i\in[L]\}$ for $j \in [m]$.
%\[
% X:=\{\pi(c_r^i):i\in[L],\ r\in[a]\}
% \qquad\text{and}\qquad
% Y_j:=\{\pi(v_j^i):i\in[L]\}\quad(j\in[m]).
%\]
If $s<R$, then $|X|\leqslant s$ and $|Y_j|\leqslant s$ for every
$j\in[m]$.
\end{lemma}

\begin{proof}
Fix a tree-decomposition of $H$ of width $s-1$, and let $j\in[m]$.
Let $A_j$ be the set consisting of the core vertices and the vertices
of test column~$j$.
The private paths $W_{j,1},\ldots,W_{j,b}$ are pairwise vertex-disjoint
connected subgraphs of $G_k-A_j$.
Every vertex of $A_j$ in layer $i$ is adjacent to $w_{j,\beta}^i$ for
every $\beta\in[b]$, and so has a neighbour on each of these paths.
By Lemma~\ref{lem:induced-construction}, $G_k$ is connected with
diameter at most $L+3$.
Since $s<R$, we have $b=(L+4)R>(L+4)s$.
Lemma~\ref{lem:induced-bag}, with $d:=L+3$ and $w:=s-1$, therefore
shows that $\pi(A_j)=X\cup Y_j$ is contained in a bag, which has at
most $s$ vertices.
\end{proof}

Now we are ready to prove Theorem~\ref{thm:induced-exponential_intro}.
We restate it for convenience of the readers.

\begin{theorem}\label{thm:induced-exponential}
For every integer $k\geqslant1$, there is a graph $G_k$ such that
\[
 \rtw(G_k)\leqslant k
 \qquad\text{and}\qquad
 \irtw(G_k)+1\geqslant\frac{8^k}{48}.
\]
\end{theorem}

\begin{proof} %[Proof of Theorem~\ref{thm:induced-exponential}] 
The claim is trivial if $k=1$. 
Now assume $k\geqslant2$. 
By Lemma~\ref{lem:induced-construction}, $\rtw(G_k)\leqslant k$.
So it suffices to show $\irtw(G_k)+1\geqslant\frac{8^k}{48}$.

Let $\phi=(\pi,p)$ be an injective induced homomorphism from $G_k$ to $H\boxtimes P$ for some graph $H$ with $\tw(H)=\irtw(G_k)$ and path $P$.
Let $s:=\tw(H)+1$.
Suppose for a contradiction that $s<R/6=8^k/48$.
Let $X:=\{\pi(c_r^i):i\in[L],\ r\in[a]\}$ and $Y_j:=\{\pi(v_j^i):i\in[L]\}$ for $j \in [m]$.
%Let $X,Y_1,\ldots,Y_m$ be the sets in Lemma~\ref{lem:induced-domains}, so $|X|\leqslant s$ and $|Y_j|\leqslant s$ for every $j\in[m]$.
By Lemma~\ref{lem:induced-domains}, $|X|\leqslant s$ and $|Y_j|\leqslant s$ for every $j\in[m]$.

For $q\in[N]$, define $\sigma_q(u):=p(u)-p(c_1^{3q+1})$ for each vertex $u$ in the block for $D_q$.
%For $q\in[N]$, let $i:=3q+1$, and define $\sigma_q(u):=p(u)-p(c_1^{3q+1})$ for each vertex $u$ in the block for $D_q$.
For any $q\in[N]$, $r \in [a]$ and $\delta\in\{-1,0,1\}$, every core vertex $c_r^{3q+1+\delta}$ is equal or adjacent to $c_1^{3q+1}$, so $\sigma_q(c_r^{3q+1+\delta})\in\{-1,0,1\}$.
For any $q\in[N]$ and $j \in [m]$, each test vertex $v_j^{3q+1}$ is at distance at most 2 from $c_1^{3q+1}$, so $\sigma_q(v_j^{3q+1})\in\{-2,-1,0,1,2\}$.
For every $q \in [N]$, let $\Lambda_q$ be the list that consists of the pairs $(\pi(u),\sigma_q(u))$ for the $3a$ core vertices $u=c_r^{3q+1+\delta}$ (for $\delta \in \{-1,0,1\}$ and $r \in [a]$), in lexicographic order of $(\delta,r)$, followed by the corresponding pairs for the test vertices $v_1^{3q+1},\ldots,v_m^{3q+1}$.
Then each $\Lambda_q$ belongs to the set
\[
 \bigl(X\times\{-1,0,1\}\bigr)^{3a}
 \times\prod_{j=1}^{m}\bigl(Y_j\times\{-2,-1,0,1,2\}\bigr),
\]
which does not depend on $q$ and has size at most
\begin{equation}\label{eq:induced-list-count}
 (3|X|)^{3a}\prod_{j=1}^{m}(5|Y_j|)
 \leqslant(3s)^{3a}(5s)^m.
\end{equation}

We claim that $\Lambda_1,\ldots,\Lambda_N$ are distinct.
%The list $\Lambda_q$ determines $D_q$.
%Indeed, s
Since $\phi$ is an injective induced homomorphism, $D_q(j,(\delta,r))=1$ if and only if $\phi(v_j^{3q+1})$ and $\phi(c_r^{3q+1+\delta})$ are adjacent in $H\boxtimes P$ by the definition of $E_{vc}$.
These two vertices are distinct, since $\phi$ is injective, so they are
adjacent if and only if their $H$-coordinates are equal or adjacent in
$H$ and their path coordinates differ by at most one.
The $H$-coordinates are recorded in $\Lambda_q$, and the difference of
the path coordinates equals
$\sigma_q(v_j^{3q+1})-\sigma_q(c_r^{3q+1+\delta})$.
Since $D_1,\ldots,D_N$ are distinct, the lists $\Lambda_1,\ldots,\Lambda_N$ are distinct.

Since $\Lambda_1,\ldots,\Lambda_N$ are distinct, \eqref{eq:induced-list-count} implies
\[
 R^m=N\leqslant(3s)^{3a}(5s)^m.
\]
Since $s<R/6$, we have $R/(5s)>6/5$ and $3s<R$.
Hence
\[
 \Bigl(\frac65\Bigr)^{35a^2}
 <\Bigl(\frac R{5s}\Bigr)^m
 \leqslant(3s)^{3a}
 <R^{3a}=2^{9a^2}.
\]
But $(6/5)^{35}>2^9$, a contradiction. 
%This contradiction shows that $\tw(H)+1\geqslant8^k/48$ for every induced representation of $G_k$ in $H\boxtimes P$, as required.
\end{proof}

\subsection{Complete factors and true twins}\label{sec:induced-twins}

Product structure theorems often include a third complete factor, as in
Theorem~\ref{thm:product}.
This subsection shows that, for induced representations, a third complete
factor has limited value, since it only encodes true twins.
Two distinct vertices $x,y$ of a graph $G$ are \defn{true twins} if
$N_G[x]=N_G[y]$.
In particular, true twins are adjacent.
Equality of closed neighbourhoods is an equivalence relation on $V(G)$,
whose classes are called \defn{true-twin classes}.
Each true-twin class is a clique, and for any two classes, either every
vertex of one class is adjacent to every vertex of the other, or no
edge joins the two classes.
Let $\mathdefn{\ttred{G}}$ be the induced subgraph of $G$ obtained by keeping one
vertex from each class.
Up to isomorphism, $\ttred{G}$ does not depend on this choice.
For every graph $G$, the product $G\boxtimes K_c$ is obtained from $G$
by replacing each vertex by a clique of $c$ pairwise true twins. The next lemma is a direct consequence of this fact. 

\begin{lemma}\label{lem:induced-true-twins}
For all graphs $G$ and $H$ and every path $P$,
\[
 G\ind H\boxtimes P\boxtimes K_c
 \text{ for some integer }c\geqslant1
 \quad\text{if and only if}\quad
 \ttred{G}\ind H\boxtimes P.
\]
For the reverse implication, $c$ can be taken to be the largest order
of a true-twin class of $G$.
In particular, if $G$ has no true twins, then
$G\ind H\boxtimes P\boxtimes K_c$ for some $c$ only if
$G\ind H\boxtimes P$.
\end{lemma}

\begin{proof}
Consider an injective induced homomorphism from $G$ to $H\boxtimes P\boxtimes K_c$.
Two vertices with the same $H$- and $P$-coordinates are adjacent, since
any two coordinates in $K_c$ are equal or adjacent.
For the same reason, every other vertex is adjacent to one of them
exactly when it is adjacent to the other.
Hence such vertices are true twins.
Representatives of distinct true-twin classes therefore have distinct
pairs of $H$- and $P$-coordinates.
Deleting the $K_c$-coordinate preserves both edges and non-edges among
vertices with distinct pairs of $H$- and $P$-coordinates, and so gives
an injective induced homomorphism from $\ttred{G}$ to $H\boxtimes P$.
Conversely, an injective induced homomorphism of $\ttred{G}$ in $H\boxtimes P$
lifts to one of $G$ in $H\boxtimes P\boxtimes K_c$, by giving every
vertex the $H$- and $P$-coordinates of the representative of its class,
and giving the vertices in each class distinct $K_c$-coordinates.
\end{proof}

To remove true twins, we add leaves.
For a graph $G$, let $\mathdefn{G^+}$ be the graph obtained from $G$ by adding,
for each vertex $v$ of $G$, two new vertices that are adjacent only to
$v$, called the \defn{private leaves} of $v$.

\begin{lemma}\label{lem:induced-leaves}
For every graph $G$, the graph $G^+$ has no true twins and satisfies
$\rtw(G^+)\leqslant\max\{\rtw(G),1\}$.
If $G^+\ind H\boxtimes P\boxtimes K_c$ for some graph $H$, some path $P$ and some
integer $c\geqslant1$, then $G\ind H\boxtimes P$.
Moreover, for every integer $t\geqslant2$, if $G$ is
$K_{3,t}$-minor-free, then so is $G^+$.
\end{lemma}

\begin{proof}
Distinct vertices of $G$ are not true twins in $G^+$, since a private
leaf of one of them is not adjacent to the other.
A vertex $v$ of $G$ and a private leaf $\ell$ of $v$ are not true
twins, since the other private leaf of $v$ is adjacent to $v$ but not
to $\ell$.
Every other pair of distinct vertices that includes a private leaf is
non-adjacent, and true twins are adjacent.
Thus $G^+$ has no true twins.
So if $G^+\ind H\boxtimes P\boxtimes K_c$, then
Lemma~\ref{lem:induced-true-twins} gives $G^+\ind H\boxtimes P$, and
restricting to the induced subgraph $G$ of $G^+$ gives
$G\ind H\boxtimes P$.

For the upper bound, let $\phi$ be an injective homomorphism of $G$ in
$H\boxtimes P$, where $P$ is a path and $\tw(H)=\rtw(G)$.
Let $H^+$ be the graph obtained from $H$ by adding two private leaves
$u_1,u_2$ to each vertex $u$ of $H$.
A tree-decomposition of $H$ extends to $H^+$ by attaching, for each
vertex $u$ of $H$, the bags $\{u,u_1\}$ and $\{u,u_2\}$ to a bag that
contains $u$.
Thus $\tw(H^+)\leqslant\max\{\tw(H),1\}$.
If $\phi(v)=(u,i)$, then map the two private leaves of $v$ to
$(u_1,i)$ and $(u_2,i)$.
The resulting map is injective, since $\phi$ is injective and
$u_1,u_2\notin V(H)$ for each $u\in V(H)$.
Each new edge is preserved, since $u_1$ and $u_2$ are adjacent to $u$
in $H^+$.
Hence $G^+\subsetsim H^+\boxtimes P$, and so
$\rtw(G^+)\leqslant\max\{\rtw(G),1\}$.

Finally, let $t\geqslant2$, and consider a minor model of $K_{3,t}$ in
$G^+$.
Every vertex of $K_{3,t}$ has degree at least $2$, whereas every
private leaf has degree~$1$.
So no branch set consists of a single private leaf, and every branch
set that contains a private leaf also contains its neighbour.
Deleting all private leaves from the branch sets therefore gives a
minor model of $K_{3,t}$ in $G$.
\end{proof}

\begin{proposition}\label{prop:induced-class}
Let $\mathcal C$ be a graph class such that $G^+\in\mathcal C$ for
every $G\in\mathcal C$, and let $w\geqslant0$ be an integer.
Then the following are equivalent:
    \begin{enumerate} %[label=\textup{(\alph*)}]
        \item every $G\in\mathcal C$ satisfies $G\ind H\boxtimes P$ for some path $P$ and some graph $H$ with $\tw(H)\leqslant w$;
        \item every $G\in\mathcal C$ satisfies $G\ind H\boxtimes P\boxtimes K_c$ for some path $P$, some graph $H$ with $\tw(H)\leqslant w$, and some integer $c\geqslant1$ that may  depend on $G$.
    \end{enumerate}
\end{proposition}

\begin{proof}
Statement (1) implies (2) by taking $c=1$.
Conversely, if (2) holds and $G\in\mathcal C$, then (2) applies to $G^+\in\mathcal C$, and Lemma~\ref{lem:induced-leaves} gives (1) for $G$.
\end{proof}

By Lemma~\ref{lem:induced-leaves}, the hypothesis of
Proposition~\ref{prop:induced-class} holds for the class of
$K_{3,t}$-minor-free graphs, for every $t\geqslant2$, and for the class
of graphs with row-treewidth at most $k$, for every $k\geqslant1$.
So, for each of these classes, a third complete factor of arbitrary order
does not improve the  bound on the treewidth of the
first factor. The same argument applied to a single graph gives the following
strengthening of Theorem~\ref{thm:induced-exponential}.

\begin{corollary}\label{cor:induced-exponential-clique}
%For every integer $k\geqslant1$, there is a graph $G_k^+$ with $\rtw(G_k^+)\leqslant k$ such that every induced representation $G_k^+\ind H\boxtimes P\boxtimes K_c$, where $P$ is a path and $c\geqslant1$, satisfies $\tw(H)+1\geqslant 8^k/48$.
For every integer $k\geqslant1$, there is a graph $G_k^+$ with $\rtw(G_k^+)\leqslant k$ such that if $G_k^+\ind H\boxtimes P\boxtimes K_c$ for some graph $H$, path $P$ and integer $c\geqslant1$, then $\tw(H)+1\geqslant 8^k/48$.
\end{corollary}

\begin{proof}
We may assume $k \geq 2$ since the case $k=1$ is obvious.
Let $G_k$ be the graph in Theorem~\ref{thm:induced-exponential}.
Then $G_k^+$ is connected, and $\rtw(G_k^+)\leqslant k$ by
Lemma~\ref{lem:induced-leaves}.
If $G_k^+\ind H\boxtimes P\boxtimes K_c$, then
$G_k\ind H\boxtimes P$ by Lemma~\ref{lem:induced-leaves}, and so
$\tw(H)+1\geqslant8^k/48$ by Theorem~\ref{thm:induced-exponential}.
\end{proof}

We now give a linear lower bound for $K_{3,t}$-minor-free graphs,
which holds even with an arbitrary third complete factor.

\begin{corollary}\label{cor:induced-k3t-lower}
%For every integer $t\geqslant3$, there is a $K_{3,t}$-minor-free graph $G$ such that every induced representation $G\ind H\boxtimes P\boxtimes K_c$, where $P$ is a path and $c\geqslant1$, satisfies $\tw(H)\geqslant t-2$.
For every integer $t\geqslant3$, there is a $K_{3,t}$-minor-free graph $G$ such that if $G\ind H\boxtimes P\boxtimes K_c$ for some graph $H$, path $P$ and integer $c\geqslant1$, then $\tw(H)\geqslant t-2$.
\end{corollary}

\begin{proof}
Let $r:=\lfloor(t+2)/2\rfloor$, so $r\geqslant2$ and
$t+1\leqslant2r\leqslant t+2$. 
Let $G$ be the complete $r$-partite graph $K_{2,\ldots,2}$. %, which is obtained from $K_{2r}$ by deleting a perfect matching (also used in Section~\ref{sec:boxicity}). 
Since $G$ has fewer than $t+3$ vertices, it is $K_{3,t}$-minor-free.
Consider an induced representation $G\ind H\boxtimes P\boxtimes K_c$.
The closed neighbourhoods of the vertices of $G$ are pairwise distinct,
so $G$ has no true twins. 
%By Lemma~\ref{lem:induced-true-twins}, we may discard the $K_c$-coordinate and consider $G\ind H\boxtimes P$.
By Lemma~\ref{lem:induced-true-twins}, $G = \ttred{G} \ind H\boxtimes P$.
Since $G$ has diameter~$2$, at most three consecutive positions of $P$
are used. If three positions are used, each end position contains exactly
one vertex: vertices in opposite end positions are non-adjacent, and each
vertex of $G$ has exactly one non-neighbour. 
Delete the vertex in the first position in this case. %, and delete no vertex otherwise.
The remaining induced subgraph $G'$ uses at most two consecutive positions
of $P$ and is either $G$ or $G$ minus one vertex. In either case,
its closed neighbourhoods are pairwise distinct. Two vertices of $G'$
with the same $H$-coordinate would be true twins, because all its used
path coordinates are equal or adjacent. Thus projection onto $H$ is
injective and maps $G'$ onto an induced subgraph of $H$.
The minimum degree of $G'$ is at least $2r-3$. Since treewidth is at least
minimum degree, $\tw(H)\geqslant\tw(G')\geqslant2r-3\geqslant t-2$.
\end{proof}

Theorem~\ref{thm:induced-product-main} and
Corollary~\ref{cor:induced-k3t-lower} leave a gap between a linear
lower bound and a quadratic upper bound on the maximum induced row-treewidth of $K_{3,t}$-minor-free graphs. By Proposition~\ref{prop:induced-class} the gap is the same with or without a third complete factor. 

\bigskip

\noindent{\bf Acknowledgement:} This work was conducted when the first author visited Monash University. He thanks its hospitality.

\end{document}